\documentclass[11pt]{article}

\usepackage[margin=1.15in]{geometry}
\usepackage{amsmath,amssymb,amsthm}
\usepackage{enumitem}
\usepackage[numbers,square]{natbib}
\usepackage{xcolor}
\definecolor{linkblue}{rgb}{0.1,0.1,0.45}
\usepackage[colorlinks=true,linkcolor=linkblue,citecolor=linkblue]{hyperref}

\newcommand{\R}{\mathbb{R}}
\newcommand{\E}{\mathbb{E}}
\newcommand{\Var}{\operatorname{Var}}
\newcommand{\Free}{\mathcal{F}}
\newcommand{\Fred}{\widehat{\mathcal{F}}_2}
\newcommand{\ProbSp}{\mathcal{P}}

\newcommand{\tv}{\tilde v}
\newcommand{\dd}{\,d}

\theoremstyle{plain}
\newtheorem{theorem}{Theorem}[section]
\newtheorem{proposition}[theorem]{Proposition}
\newtheorem{corollary}[theorem]{Corollary}
\newtheorem{lemma}[theorem]{Lemma}
\theoremstyle{definition}
\newtheorem{definition}[theorem]{Definition}
\theoremstyle{remark}
\newtheorem{remark}[theorem]{Remark}

\title{Equilibrium Prices in Heterogeneous Financial Markets:\\
A Free Energy Approach}
\author{Carlos Garc\'{\i}a-Azpeitia\thanks{Departamento de Matem\'aticas y Mec\'anica, IIMAS-UNAM. Apdo. Postal
20-126, Col. San \'Angel, Mexico City, 01000, Mexico. cgazpe@aries.iimas.unam.mx. ORCID:
\mbox{0000-0002-6327-1444}.}}
\date{}

\begin{document}
\maketitle

\begin{abstract}
\noindent
We model a financial market as a population of agents heterogeneous in
holdings, valuations, and types, coupled through a single market-clearing
price. One free energy sets the trading utility against the entropy of the
population and adds three pulls on valuations, chartist, fundamental and herd.
Every market in the paper follows from it by freezing components of the
population. Freezing the valuation law and the type law reduces it
to the free energy of trading. Under the clearing price the dynamics descends this free energy without the cost of
the holdings, and it can rest only at a unique statistical equilibrium, the Boltzmann law, in which the holdings spread around the optimal ones. With CARA--Gaussian utility the equilibrium price is the responsiveness-weighted average valuation,
discounted by the supply. Freezing the valuation law
alone lets the type law move as well, and the dynamics can then rest
only at logit fixed points over types. We prove that these equilibria exist for every herd weight. The herd and chartist pulls can make the equilibrium multiple, and we show that in two camps,
once they outweigh the responsiveness and the entropy, the market can have two stable equilibria, a
bull and a bear.
\end{abstract}

\medskip
\noindent\textbf{Keywords:} heterogeneous agents, free energy, market clearing,
Fokker--Planck equation, Boltzmann--Gibbs law, logit dynamics, bifurcation.

\section{Introduction}
\label{sec:intro}

The price of an asset aggregates the opinions of the traders who meet in
the market. A model whose agents hold the same opinion leaves the price
nothing to aggregate, and this is the standing criticism of the
representative agent, made by \citet{Kirman1992}, and of the model with a few hand-picked types.
Information economics makes the point sharply. In \citet{Grossman1976} the
equilibrium price is the channel through which diverse private signals
become public. \citet{GrossmanStiglitz1980} push it to an
impossibility, since a price that aggregated information perfectly would
destroy the incentive to acquire information in the first place.
\citet{Hellwig1980} carries the programme to a large market of many traders
heterogeneous in both risk aversion and signal precision. The heterogeneous-agent
models of \citet{BrockHommes1998} replace the homogeneous rational agent by agents with different
beliefs. Their traders choose among forecasting rules
according to the profits that each rule has earned. \citet{Hommes2006} surveys these models, and it is the
main source of the economic ideas of the present paper, chartists and fundamentalists, herding, switching between
rules and its bifurcations.

The model built here takes that side of the argument. Its state is the
population of traders, so that heterogeneity is carried in
the state rather than averaged out of it, and aggregation is an output. Each
trader carries three attributes. Its \emph{holding} $q\in\R$ is the signed
quantity of the asset it carries, long if positive and short if negative.
Its \emph{valuation} $v\in\R$ is its estimate of the asset's discounted
future payoff, the
analogue of the forecast of \citep{BrockHommes1998} and of the posterior mean
of \citep{Grossman1976,Hellwig1980}, as Remark~\ref{rem:valuation} explains. Its
\emph{type} $a$ is a bundle of characteristics, such as its risk
aversion, the precision of its valuation, and its horizon. In the limit
of many traders this population is $\rho_t(q,v,a)$, over holdings,
valuations, and types. The population factors into three components,
\begin{equation}
  \rho(q,v,a)\;=\;\varrho(q\mid v,a)\,\mu(v\mid a)\,n(a) .
  \label{eq:intro-factors}
\end{equation}
The \emph{holding law} $\varrho$ gives the holdings of the agents with valuation $v$ and type $a$, the
\emph{valuation law} $\mu$ the valuations within type $a$, and the \emph{type law} $n(a)$ the fraction of the
population of type $a$.

The paper has two parts. Part~\ref{part:one} starts from
the motion of individual traders, who move only their holdings, and derives the equation of the holding law
$\varrho$ in the limit of many traders. Part~\ref{part:two}
starts instead from a free energy for the population $\rho$, from which every market of the paper follows,
Part~\ref{part:one} included. From it Part~\ref{part:two} deduces how the holdings and the types move, both in
the full dynamics, where they move together, and in the adiabatic limit, in which holdings move much faster than
types.

\subsection*{Part~\ref{part:one}: A free energy derived from optimising traders}

In Section~\ref{sec:mckean} the traders keep their valuations and types, and
only the holdings move. Each trader moves its holding at the rate
$w(q,v,a)-p_t$, its propensity to trade. Here $w$ is its reservation price,
the price at which it neither buys nor sells a further unit, and $p_t$ is the
price, common to all. Its private inference of the reservation price adds a
random term of strength $\theta$. In the limit of many traders, at a given
price the holding law satisfies, for every valuation $v$ and type $a$, the \emph{trading equation}, a Fokker--Planck equation,
\begin{equation}
  \partial_t\varrho_t\;=\;-\,\partial_q\bigl(\varrho_t\,(w-p_t)\bigr)
  \;+\;\theta\,\partial_q^2\varrho_t .
  \label{eq:intro-fp}
\end{equation}
The price clears the market by keeping
the mean holding of the population at the net supply $\bar s$, the
quantity of the asset outstanding per trader, at every instant. This is the \emph{clearing condition}
\begin{equation}
  \E_{\rho_t}[q]\;=\;\int q\,\rho_t\dd q\dd v\dd a\;=\;\bar s .
  \label{eq:intro-clearing}
\end{equation}
Clearing sets the price at the population average of the
reservation prices, $p_t=\int w\,\rho_t\dd q\dd v\dd a$, and with this price the trading equation~\eqref{eq:intro-fp}
becomes the McKean equation~\eqref{eq:mckeanfull}, introduced by
\citet{McKean1966}, in which each agent moves under an
individual field that depends on the whole population.

Section~\ref{sec:gradient} studies the free energy that arises from the \emph{utility} of a trader,
$U(q,p,v,a)=\int_0^qw(q',v,a)\dd q'-qp$, so that $w-p=\partial_qU$.
Every trader thus moves its holding along the gradient of its utility. It buys
and sells where this raises $U$, and rests where $U$ is
maximal, so it optimises. In the CARA--Gaussian case
the utility is $U=q(v-p)-\tfrac12\gamma\sigma^2q^2$, the expected profit of
the holding minus a risk penalty. It is the certainty equivalent of
an investor with constant absolute risk aversion $\gamma$ for whom the payoff is
Gaussian with mean $v$ and variance $\sigma^2$. With the utility, the trading equation~\eqref{eq:intro-fp}
that many traders obey is generated by a single functional, the \emph{free energy}
\begin{equation}
  \Free_1[\varrho](p)\;:=\;
  \underbrace{-\int U(q,p,v,a)\,\varrho\,\mu\,n\dd q\dd v\dd a}_{\text{negative average utility}}
  \;+\;
  \underbrace{\theta\int\varrho\log\varrho\;\mu\,n\dd q\dd v\dd a}_{\text{negative entropy}} ,
  \label{eq:F-def}
\end{equation}
as $\partial_t\varrho_t=\partial_q\bigl(\varrho_t\,\partial_q(\delta\Free_1/\delta\varrho)\bigr)$. In this form the holding law moves against the
derivative of $\delta\Free_1/\delta\varrho$, the marginal free energy of a
position. As in statistical mechanics, $\Free_1$
sets an energy against an entropy. Its first term decreases as the traders move towards better positions. The entropy measures how widely the traders are dispersed, and its
weight $\theta$ is a \emph{temperature}, which measures how far traders
stay from their optima.

Under clearing the price moves with the population, and it becomes the Lagrange multiplier of the
constraint \eqref{eq:intro-clearing} for the \emph{zero-cost free energy}
$\Free_1^{\circ}=\Free_1-p\,\E_{\rho}[q]$, which does not depend on the price.
By Theorem~\ref{prop:cleardescent} this energy decreases along
the trading equation~\eqref{eq:intro-fp} and the clearing
condition~\eqref{eq:intro-clearing}. The dynamics can rest only at
the critical points of $\Free_1^{\circ}$ among the populations that clear,
and Theorem~\ref{thm:equilibrium} shows that
there is exactly one, the minimiser of $\Free_1^{\circ}$, whose holding law is the Boltzmann law, also called a
Gibbs measure,
\begin{equation}
  \varrho_*(q\mid v,a)\;\propto\;e^{U(q,p_*,v,a)/\theta} .
  \label{eq:intro-boltzmann}
\end{equation}
This resting
population, in which the price clears and the holdings spread around the maximisers of $U$ at the price
$p_*$, is the analogue of the statistical equilibrium of \citet{Foley1994}.

With the
CARA--Gaussian utility the equilibrium price is
\begin{equation}
  p_*\;=\;\frac{\int\kappa\,v\,\rho_*\dd q\dd v\dd a\;-\;\bar s}
  {\int\kappa\,\rho_*\dd q\dd v\dd a},
  \qquad
  \kappa\;=\;\frac{1}{\gamma\sigma^2},
  \label{eq:intro-price}
\end{equation}
the average valuation weighted by the \emph{responsiveness}
$\kappa$ and discounted by the net supply
$\bar s$. It does not depend on the temperature $\theta$. This is the continuous-population analogue of
the clearing price of \citep{Grossman1976,Hellwig1980}, where the valuations are posterior means that also
condition on the price, and with the valuations given it is exactly the single-asset price of
\citet{Lintner1969}. The maximiser of $U$ is then the mean--variance holding
$\kappa(v-p_*)$, the demand of each investor in \citep{Lintner1969}, which each agent holds on average.

\subsection*{Part~\ref{part:two}: A general free energy with dynamics and multiple equilibria}

Section~\ref{sec:typechannel} writes one free energy $\Free$ for the whole
population $\rho$. It keeps the two terms of Part~\ref{part:one}, the trading utility
and the entropy, and adds three pulls on valuations, each
towards an anchor. A \emph{chartist} pull makes a valuation \emph{chase} the
price, a \emph{fundamental} pull draws it towards the value of the asset
that the trader's information indicates, and a \emph{herd} pull draws it
towards the valuations of the crowd. The first two recall the chartist and
fundamentalist forecasts of \citet{FrankelFroot1986}, and the third the social
interactions of \citet{BrockDurlauf2001}. Each type puts its own
weights on the chartist and fundamental pulls, and all types share one herd
weight. To \emph{freeze} a component of~\eqref{eq:intro-factors} is to hold it
constant in time, and every market in the paper is $\Free$ with some components
frozen. Freezing the valuation law gives, by Theorem~\ref{prop:reduction}, the market
that Part~\ref{part:two} studies, the endogenous-valuation market, with free
energy $\Free_2[\varrho,n]$. Freezing the type law as well reduces $\Free$ to
the free energy $\Free_1[\varrho]$ of Part~\ref{part:one},
where only the holdings move.

From Section~\ref{sec:geometry} on, the set $A$ of types is finite.
Section~\ref{sec:geometry} derives from $\Free_2$ how the holding law $\varrho$
and the type law $n$ move. The first variation of $\Free_2$ in each of them
is a field, which says how $\Free_2$ changes when one agent moves. Every agent
trades its holding and switches its type to lower the energy it carries, and
a random term of strength $\theta$ enters both moves. A holding changes continuously, so the holding law moves down
the field, which is trading. A type changes by a jump, so agents migrate
between the types, the \emph{camps}. An agent decides whether to change camp by
comparing the \emph{type energies} $E(a)=E[\varrho,n](p,a)$ it carries in the camps, whose average is
$\Free_2$ without the type entropy, $\Free_2[\varrho,n]=\int E\,n+\theta\int n\log n$. Agents switch camps by
the \emph{migration equation} with its \emph{logit rates}
\begin{equation}
  \partial_t n_t(a)\;=\;\sum_{a'\in A}\bigl[\lambda_{a'\to a}\,n_t(a')
  -\lambda_{a\to a'}\,n_t(a)\bigr] ,
  \qquad
  \lambda_{a\to a'}\;=\;\lambda\,e^{-[E(a')-E(a)]/2\theta} ,
  \label{eq:flowtype-a}
\end{equation}
where $\lambda_{a\to a'}$ is the rate at which an agent leaves camp $a$ for
camp $a'$ and $\lambda>0$ is a base switching rate. The type energy sets these
rates with logit odds between two camps, so an agent moves to a camp of lower energy more often than back.
Since the valuation law is frozen, the pulls on
valuations act only through this migration.

 In this way the \emph{full dynamics} consists of the trading equation~\eqref{eq:intro-fp}, the migration equation~\eqref{eq:flowtype-a} and the
clearing condition~\eqref{eq:intro-clearing}.
As in Part~\ref{part:one}, the clearing price is the
multiplier of the clearing condition, and without chasing of the price Theorem~\ref{prop:pricedescent} shows that the
zero-cost free energy $\Free_2^{\circ}=\Free_2-p\,\E_{\rho}[q]$ decreases along the dynamics.
However, the full dynamics is a coupled system. The type energies depend on the current holding law
of every camp, so the migration equation is not closed for the type law and must be solved together with
the trading equation on every fibre.

From Section~\ref{sec:typeF} on, for the sake of simplicity, the utility is CARA--Gaussian.
Section~\ref{sec:typeF} works in the adiabatic limit, a
separation of timescales in which
holdings are rebalanced much faster than agents change type, as in modern electronic
markets. Between two changes of type the holding law settles at the Boltzmann law $\varrho_*$ and the price at the
clearing price $p_*=p_*(n)$ of the current type law. Agents then compare the camps by the
\emph{reduced type energy} $\widehat{E}=\min_\varrho E$, which is $E$ at $\varrho_*$ and $p_*$, and switch types by the
\emph{reduced migration equation}, the migration equation~\eqref{eq:flowtype-a} with $\widehat{E}$ in place of $E$,
a closed equation for the type law. By Theorem~\ref{prop:reduceddescent}, without chasing of the price, it descends
the \emph{reduced zero-cost free energy} and rests exactly at the \emph{logit fixed points}
\begin{equation}
  n_*(a)\;\propto\;e^{-\widehat{E}[n_*](p_*,a)/\theta}
  \label{eq:intro-logit}
\end{equation}
at the clearing price $p_*$. Through the herd and the clearing price, $\widehat{E}$ depends on the type law, so
\eqref{eq:intro-logit} is an equation for $n_*$, not an explicit formula. The reduced migration equation is the analogue
of the discrete choice of \citet{BrockHommes1997} and \citep{BrockHommes1998}, although in
\citep{BrockHommes1997,BrockHommes1998} the switching is not derived from an energy, and it can be chaotic when
forecasts follow past prices and the intensity of choice is high. Its logit fixed points are the
analogues of the discrete-choice equilibrium of \citep{BrockHommes1998} and, through the herd, of the discrete choice with
social interactions of \citep{BrockDurlauf2001}.

Section~\ref{sec:typeequil} studies the existence and the multiplicity of the
equilibria, the states at which the dynamics does not move. In
Theorem~\ref{thm:equivalence} we prove that the full dynamics and the
reduced migration equation rest at the same states, in which the holding law is the Boltzmann
law~\eqref{eq:intro-boltzmann}, the price clears~\eqref{eq:intro-clearing} and the type law is a logit fixed
point~\eqref{eq:intro-logit}. The same theorem shows that an equilibrium exists for every herd weight, and that it is unique
for a weak herd without chasing of the price.
In general the equilibrium need not be unique, and non-uniqueness is how the model
accounts for bull and bear markets.

Section~\ref{sec:pitchfork} builds the smallest example, two camps identical in every primitive
except the type-mean valuation, an optimist and a pessimist, and reduces the analysis
of its equilibria to two parameters. The parameter $\alpha$ measures how much the fundamental
pull favours one camp, relative to a balanced fundamental at which the two camps can rest at equal size, and $\beta$
how much the herd and chartist weights exceed the responsiveness, relative to the temperature.
Theorem~\ref{thm:pitchfork} separates three regimes. In the relevant one, $\beta>1$ and $|\alpha|$ is below a
threshold set by $\beta$, and the market has two equilibria that are stable under the reduced migration equation, a
bull and a bear, between which history selects. This stability, unlike the equilibria, relies on the adiabatic
limit. Since $\beta$ grows with the chartist weight, a strong enough chartist pull can split the market even without
a herd. In the plane of $(\alpha,\beta)$ this region ends in a cusp at $(0,1)$, the analogue of the one with which
\citet{Zeeman1974} described bull and bear markets. Along $\alpha=0$ the market passes at $\beta=1$ from one to two
stable equilibria in a pitchfork, which has its analogues in the herding model of \citet{Lux1995} and in the
discrete choice with social interactions of \citep{BrockDurlauf2001}, whose equilibria are the rest points of the
mean dynamics that \citet{BlumeDurlauf2003} derive from strategy revision. In these models an agent's state is only
its choice between two options, while here each agent also carries a holding, which it trades at the clearing price.

\subsection*{Contribution and relation to the literature}

The paper gives one variational structure to similar models that the literature
builds separately, and its aim is to recover their equilibria from one free energy. Their analogues for
competitive clearing \citep{Lintner1969}, discrete choice
\citep{BrockHommes1998}, and choice with social interactions
\citep{BrockDurlauf2001} appear as critical points of this free energy. Several ingredients are known, the clearing
price, the steepest descent of the Fokker--Planck equation
of \citet{JordanKinderlehrerOtto1998}, the Lyapunov function of logit dynamics in potential
games of \citet{HofbauerSandholm2007}, and the two-camp herding equation of
\citep{Lux1995}. What is new is one free energy for trading under clearing and
logit switching between camps, an energy balance in which
chasing the price feeds power into the population, the result that the full
dynamics and the reduced migration equation rest at the same states, and a condition for a
bull and a bear in which the responsiveness works against the herd and chartist pulls. The free energy fixes where the motion can
rest and the energy it descends without chasing of the price. Its first variation is the field to
which every agent responds by trading and by switching.

The construction is close to the mean-field games of
\citet{LasryLions2007} and \citet{HuangMalhameCaines2006}, which also describe a large
population by a McKean--Vlasov, equivalently Fokker--Planck, equation coupled through an aggregate. In the
mean-field-game pricing of \citet{FujiiTakahashi2022} and \citet{GomesSaude2021}
the price is likewise set by the balance of supply and demand, of which
it is the Lagrange multiplier in \citep{GomesSaude2021}, and the heterogeneous-agent
macroeconomics of \citet{AchdouHanLasryLionsMoll2022} shares the same two
ingredients. The agents of these models solve an intertemporal control
problem, while the agents here ascend a utility, as the agents of
\citet{DegondLiuRinghofer2014} descend their own cost, a descent that in potential games is a Wasserstein gradient flow of a free energy
with Gibbs equilibria.

Since the agents ascend a utility, trading at a
fixed price is, on every fibre and under conditions on the utility, a Wasserstein gradient flow, the steepest descent of
$\Free_1$ in the optimal-transport geometry of
\citep{JordanKinderlehrerOtto1998}, developed by \citet{Otto2001} and
\citet{AmbrosioGigliSavare2008}, and migration at a frozen holding law and a fixed price is a steepest descent of $\Free_2$ in the
discrete transport of
\citet{ErbarFathiLaschosSchlichting2016}. Under clearing the zero-cost free energy
still decreases without chasing of the price, but whether the dynamics remains a steepest descent is
open in general. The paper does not rely on steepest descent in these geometries, but discusses it for the
interested reader in Remarks~\ref{rem:steepest}, \ref{rem:steepestclearI}, \ref{rem:steepestII},
\ref{rem:steepestclear} and~\ref{rem:reducedsteepest}. A close economic use of a
Wasserstein gradient flow is the reallocation of
firms across sectors of \citet{FabbriFiaschiRicci2025}. \citet{Follmer1974} describes an economy of
interacting agents by Gibbs laws, whose phases minimise a free energy per agent and can split in two when the
interaction is strong. The statistical equilibrium of \citep{Foley1994} reads a market through entropy, and
\citet{MacKay2026} obtains the entropy of a class of agent-based
exchange economies as the logarithm of a partition function.

The free energy is offered here as a close description of markets rather than
an exact one. Some markets fall outside it and are not studied here. A guru influences others without being
influenced, so the herd is not mutual and the population has no energy.
When agents hold several assets, the field of motion is in general not a
gradient,
and then no energy governs it, as Remark~\ref{rem:gradient-no} explains. With chasing of the price the free energy
still applies, but the moving price can feed energy into the population, so the
energy need not decrease and cycles like those of \citep{BrockHommes1998} are
no longer ruled out. These cycles are also left aside. None of these dynamics need decrease an energy, yet each may still
rest near the critical points of a free energy, and with chasing of the price the paper shows that it
rests exactly at them. These critical points then serve as approximate
equilibria.

\part{The exogenous-valuation market}
\label{part:one}

\section{The McKean equation of a population of traders}
\label{sec:mckean}
\label{sec:debates}

Part~\ref{part:one} starts from the motion of individual traders and
derives, formally, the equation of the whole population.
Section~\ref{sec:state} writes how each trader trades as it infers the worth
of the asset. Section~\ref{sec:mckean-eq} groups the traders that share a
valuation and a type, and at a given price, as their number grows, their holding law obeys a
Fokker--Planck equation. Section~\ref{sec:clearing} lets the clearing price
couple the groups, which in the limit of many traders gives the trading
equation~\eqref{eq:intro-fp} and the clearing condition~\eqref{eq:intro-clearing}
of the introduction and one
McKean equation for the population.

\subsection{The motion of a trader who infers the worth of the asset}
\label{sec:state}

Consider a market of $N$ traders, indexed by $i=1,\dots,N$. Trader $i$
carries three attributes. Its \emph{holding} $q_i(t)\in\R$ is the signed
position it carries in the asset, long if positive and short if negative.
Its \emph{valuation} $v_i\in\R$ is its estimate of the discounted future
payoff. Its
\emph{type} $a_i\in A$ collects its other characteristics, such as its risk aversion, the precision of its valuation, and its
horizon. The type space $A$
is a measurable space. Traders read different information, so they hold
different valuations, and the model must account for this disagreement.

Part~\ref{part:one} assumes that a trader neither revises its
valuation nor changes its type, so that $v_i$ and
$a_i$ are fixed and the holding is the only variable with an equation.
The assumption rests on a separation of timescales. A portfolio is
rebalanced faster than a valuation is revised, and far faster than the
population turns over.

\begin{remark}[The word valuation]
\label{rem:valuation}
We adopt the single word \emph{valuation} for an expectation of the
payoff, never the payoff itself and never the price. The valuation is the analogue of the
forecast of \citep{BrockHommes1998},
and of the posterior mean $\E[\text{payoff}\mid\text{signal},\text{price}]$ of
\citep{Grossman1976,Hellwig1980}, which combines the trader's private signal with the price. In both the
valuation moves. The forecast is recomputed each period from past prices, and the posterior moves with the price.
The two parts of the posterior separate in \citep{GrossmanStiglitz1980}, whose informed traders observe the
signal and whose uninformed traders read only the price.
\end{remark}

Trading is modelled by a field. At the holding $q$ a trader of valuation
$v$ and type $a$ has a \emph{reservation price} $w(q,v,a)\in\R$, the
price at which it neither buys nor sells a further unit of the asset. The
reservation price does not depend on the market price $p$, and the
\emph{propensity to trade} is the gap $w-p$,
positive when it wishes to buy and negative when it wishes to sell. The
trader takes the price path as given, and its holding follows
\begin{equation}
  dq_i(t)\;=\;\bigl(w\bigl(q_i(t),v_i,a_i\bigr)-p_t\bigr)\dd t
  \;+\;\sqrt{2\theta}\;dW^i_t ,
  \qquad i=1,\dots,N,
  \label{eq:sde}
\end{equation}
where $W^1,\dots,W^N$ are independent Brownian motions, independent also
of the initial holdings $q_i(0)$. The valuation and
the type enter \eqref{eq:sde} as parameters, and only the holding is
integrated.

The Brownian term is not noise trading. Two traders of the same valuation and the
same type do not hold the same position. Each works out the worth of the
asset from its own private information, so at each instant it trades on a
momentary estimate $w(q,v,a)+\xi_t$ of its reservation price, where
$\xi_t$ is the error of its inference at that instant. When the error is a
white noise, $\xi_t\dd t=\sqrt{2\theta}\,dW^i_t$, trading on this estimate,
$dq_i=(w+\xi_t-p_t)\dd t$, is exactly \eqref{eq:sde}. The Brownian term is
this private inference. The parameter $\theta>0$, the \emph{temperature} of the
market, measures its size, and as $\theta\to0$ the holding follows the
field without error. A trading speed $k$ would multiply the rate
$w+\xi_t-p_t$ by $k$, and in the time $kt$ this only multiplies the
temperature by $k$, so we take the speed to be one.

\subsection[The Fokker--Planck equation of a group of traders at a given price]{The Fokker--Planck equation of a group of traders at a given price}
\label{sec:mckean-eq}

Since the pair $(v_i,a_i)$ enters \eqref{eq:sde} as a parameter and never
moves, the trader carries it for the life of the market, and a pair
$(v,a)$ is called a \emph{fibre}. As the number of traders grows, the
fraction of the traders whose fibre lies in a given set tends to the mass that
the \emph{valuation--type law} $\nu(v,a)$ gives that set. A trader on
the fibre $(v,a)$ draws its initial holding
from a law $\varrho_0(q\mid v,a)$. At a given price path the $N$ holdings
follow \eqref{eq:sde} with no interaction, so the traders are independent given
their fibres, and the holding of a trader on the fibre $(v,a)$ has at time $t$
a law that depends only on the fibre, the \emph{holding law}
$\varrho_t(q\mid v,a)$. The fraction of the $N$ traders whose holding and
fibre lie in a given set is then an average of $N$ independent indicators, and
by the law of large numbers it tends, as $N$ grows, to the mass that the
population $\rho_t$ of \eqref{eq:intro-factors}, a probability measure on $\R\times\R\times A$, gives
that set, where the valuation--type law is
\begin{equation}
  \nu(v,a)=\mu(v\mid a)\,n(a) ,\qquad \rho_t=\varrho_t\,\nu .
  \label{eq:nu-rho}
\end{equation} The population $\rho_t$ is therefore the state of
the market, and the holding law $\varrho_t$ is its only factor that moves.

All traders
on the fibre $(v,a)$ obey the same equation, with the same drift
$w(\cdot,v,a)-p_t$, so their
holding law obeys the Fokker--Planck equation of that diffusion.
This is the equation~\eqref{eq:intro-fp} of the
introduction, on every fibre. It is
\eqref{eq:sde} written for a density instead of a trajectory. The
derivatives are taken in the holding $q$ alone, so
the holding law stays normalised on every fibre. The drift moves the
holdings in the direction each trader prefers, since $w-p$ is what a further unit
is worth to the trader net of its price, and the private inference disperses
them. The valuation--type law $\nu$ is a datum that Part~\ref{part:one} does
not determine, so the equilibrium of Part~\ref{part:one} is an equilibrium for
the given $\nu$. The price path $p_t$ is common to every fibre and is still
taken as given, and the next section determines it.

\subsection[The McKean equation of many traders at the clearing price]{The McKean equation of many traders at the clearing price}
\label{sec:clearing}

At each instant
the asset trades at a single price $p_t$, the one that keeps the
positions carried by the population equal to the stock outstanding. Among
$N$ traders this reads
\begin{equation}
  \frac1N\sum_{i=1}^N q_i(t)\;=\;\bar s ,
  \label{eq:clearing-N}
\end{equation}
with $\bar s$ the net supply per trader, which stays fixed as the market
grows. One may set $\bar s=0$, which describes a market in
which longs and shorts cancel, as in a pure derivatives market. We carry
$\bar s$ explicitly because real equities, bonds, and commodities have
positive net supply.

The traders interact only through the price, which clearing
\eqref{eq:clearing-N} sets from averages over all of them. In a finite market
the price therefore moves with the average error of the private inferences,
which is of order $N^{-1/2}$, so every trader depends on every other and the
traders are not independent. As the market grows this error disappears.
Formally, in the limit the price is a deterministic path that no single
trader can move, so each trader is right to take it as given in \eqref{eq:sde}, and the traders
are again independent. Each
holding law then obeys the
Fokker--Planck equation~\eqref{eq:intro-fp} at the price $p_t$, and by the law
of large numbers the average holding in \eqref{eq:clearing-N} tends to
$\E_{\rho_t}[q]$, so \eqref{eq:clearing-N} becomes the clearing
condition~\eqref{eq:intro-clearing}. The dynamics of many traders therefore
consists of the trading equation~\eqref{eq:intro-fp} and the clearing
condition~\eqref{eq:intro-clearing}.

\medskip
\noindent\textbf{(H1) Decay at large holdings.}\quad For every fibre there are constants $C,c,k>0$ such that at
every time the
holding law and the field satisfy
\[
  \varrho_t(q)\;\le\;C\,e^{-c|q|},\quad
  \bigl|\partial_q\varrho_t(q)\bigr|\;\le\;C\,(1+|q|)^k\,\varrho_t(q),
  \qquad\qquad
  \bigl|w(q,v,a)\bigr|\;\le\;C\,(1+|q|)^k .
\]

\medskip

The decay condition \textup{(H1)} lets us integrate by parts in the holding
without boundary terms. Together the bounds make the fields grow at most polynomially, so the exponential
decay of the holding law makes the flow of traders vanish at large holdings. As for the heat equation, whose
solutions are unique only in a class that limits their growth at infinity, \textup{(H1)} restricts the
solutions considered, not the model. Economically the condition is realistic. Almost no trader
holds a very large position, as wealth limits positions, and the density of traders
does not change abruptly between neighbouring large positions. In the CARA--Gaussian case the reservation price is
linear, and every Gaussian holding law satisfies \textup{(H1)}, among them the
Boltzmann law \eqref{eq:intro-boltzmann}.

To find the price that keeps \eqref{eq:intro-clearing}, insert
\eqref{eq:intro-fp} into the rate of change of the mean holding and integrate
by parts in the holding. The boundary terms are $\varrho_t$ and
$q\,\bigl(\varrho_t\,(w-p_t)-\theta\,\partial_q\varrho_t\bigr)$, and they vanish at large
holdings by \textup{(H1)}, since each is at most a polynomial times $\varrho_t$, which
decays exponentially. Hence
\begin{equation}
  \begin{aligned}
  \frac{d}{dt}\,\E_{\rho_t}[q]
  &\;=\;\int q\Bigl[-\partial_q\bigl(\varrho_t\,(w-p_t)\bigr)+\theta\,\partial_q^2\varrho_t\Bigr]\nu\dd q\dd v\dd a\\
  &\;=\;\int(w-p_t)\,\varrho_t\,\nu\dd q\dd v\dd a
  \;=\;\int w\,\rho_t\dd q\dd v\dd a\;-\;p_t ,
  \end{aligned}
  \label{eq:meanrate}
\end{equation}
since $\int\partial_q\varrho_t\dd q=0$ and $\rho_t$ has mass one. For a
population that starts
cleared, \eqref{eq:intro-clearing} therefore holds at every instant exactly
when the price is the population average of the reservation prices,
\begin{equation}
  p_t\;=\;\int w(q,v,a)\,\rho_t\dd q\dd v\dd a .
  \label{eq:pricemean}
\end{equation}
With this price, since $\rho_t$ has mass one, \eqref{eq:intro-fp}
becomes
\begin{equation}
  \partial_t\varrho_t\;=\;-\,\partial_q\Bigl(\varrho_t\int\bigl(w(q,v,a)-w(q',v',a')\bigr)\,\rho_t(dq',dv',da')\Bigr)
  \;+\;\theta\,\partial_q^2\varrho_t ,
  \label{eq:mckeanfull}
\end{equation}
in which a trader moves by the average of the gaps between its
reservation price and those of the other traders. An equation of this kind is a
\emph{McKean equation} \citep{McKean1966}. It does not contain the supply
and keeps the mean holding at whatever value it starts from, so it is
equivalent to the trading equation~\eqref{eq:intro-fp} with the clearing condition~\eqref{eq:intro-clearing} only for a
population that starts cleared.

\begin{remark}[How the limit can be justified rigorously]
\label{rem:manytraders}
In a finite market clearing \eqref{eq:clearing-N} holds the average
holding fixed, so the average of the increments $dq_i$ in \eqref{eq:sde}
vanishes at every instant, which gives the price
\[
  p_t\dd t\;=\;\frac1N\sum_{j=1}^N w\bigl(q_j(t),v_j,a_j\bigr)\dd t
  \;+\;\sqrt{2\theta}\;\frac1N\sum_{j=1}^N dW^j_t ,
\]
the average reservation price plus the average error of the private
inferences. Put back into \eqref{eq:sde}, it moves each trader by the average
of the gaps between its reservation price and those of the other traders,
\[
  dq_i\;=\;\frac1N\sum_{j=1}^N\Bigl[w\bigl(q_i,v_i,a_i\bigr)-w\bigl(q_j,v_j,a_j\bigr)\Bigr]\dd t
  \;+\;\sqrt{2\theta}\,\Bigl(dW^i_t-\frac1N\sum_{j=1}^N dW^j_t\Bigr).
\]
This is a system of $N$ particles with the pairwise drift of the McKean
equation~\eqref{eq:mckeanfull}, plus a common noise of variance $2\theta t/N$.
The passage to many traders is the propagation of chaos of this system
\citep{McKean1966}. If the traders start as independent draws from $\rho_0$,
any fixed group of them remains independent in the limit, and each has the law
$\rho_t$ that solves \eqref{eq:mckeanfull}. When $w$ is
Lipschitz in the holding, the coupling argument of \citet{Sznitman1991} proves this for a
bounded drift, independent noises and independent initial holdings. Here the drift can be unbounded, the noise
has the common part above, the initial holdings clear and $w$ need not be Lipschitz in the holding, so the passage
to the limit is formal until the argument is adapted, which is not done here. In economics the same
limit is the continuum of traders with which \citet{Aumann1964} idealises
perfect competition, where price taking is exact, and the large market of
\citep{Hellwig1980}, where the noise of the signals leaves the
price by the law of large numbers, as the private inferences leave it here.
\end{remark}

\section[The free energy of optimising traders]{The free energy of optimising traders}
\label{sec:gradient}

The reservation price $w$ carries the whole of the trader's behaviour, and so far it has
been left unspecified. Section~\ref{sec:gradient-yes} writes the
propensity to trade as the derivative of a utility.
Section~\ref{sec:freeenergy} computes the rate at which the trading equation~\eqref{eq:intro-fp} dissipates the free energy $\Free_1$
of~\eqref{eq:F-def} with any price path, and shows that this
rate vanishes only at the Boltzmann law at the current price. Section~\ref{sec:constraint} lets clearing set the price and proves
that the zero-cost free energy $\Free_1^{\circ}$ decreases along
the trading equation~\eqref{eq:intro-fp} with the clearing
condition~\eqref{eq:intro-clearing}, and that the dynamics can rest only at the Boltzmann law at a clearing price.

\subsection{Gradient fields as utilities}
\label{sec:gradient-yes}

Since the holding is a single number, the propensity to trade is the
derivative in the holding of a \emph{utility},
\begin{equation}
  U(q,p,v,a)\;:=\;W(q,v,a)\;-\;qp ,\qquad W(q,v,a)\;:=\;\int_0^q w(q',v,a)\dd q' ,
  \label{eq:worthsplit}
\end{equation}
where the \emph{worth} $W$ is what a holding is worth to the agent, and $qp$ is what the holding costs at
the market price. The agent then optimises, since it buys and sells where
this raises $U$, and rests where $U$ is maximal. The
function $U$ is a utility by construction, because it
is the potential whose ascent the observed trading realises.

The utility need not be the classical one. The decomposition
\begin{equation}
  U(q,p,v,a) \;=\; \underbrace{q(v-p)-\tfrac12\gamma(a)\sigma^2(a)\,q^2}_{\text{rational (CARA--Gaussian)}}
  \;+\; \underbrace{B(q,v,a)}_{\text{behavioural}}
  \label{eq:u-decomp}
\end{equation}
separates the classical part of the utility from the rest. In the first block $\gamma(a)>0$ is the absolute risk
aversion of the type and $\sigma^2(a)$ the variance of the payoff given its information, and it is the
certainty equivalent of a CARA investor whose payoff is Gaussian with mean $v$, expected profit minus a risk penalty,
an instance of the expected return--variance rule of \citet{Markowitz1952}. The block $B$ is whatever else
shapes the agent's preferences over holdings, for instance aversion to
realising losses, attachment to round positions, or inertia. A non-zero $B$
makes the agent behavioural but still an optimiser, since it changes only
the shape of $U$.
In this paper ``rational'' means $B\equiv0$ in \eqref{eq:u-decomp}, that
is, the \emph{CARA--Gaussian case}, and it
is assumed only where explicit formulas are needed. There the reservation price is the valuation less a risk
discount proportional to the holding, $w(q,v,a)=v-\gamma(a)\sigma^2(a)\,q$, so the agent rests at its mean--variance
holding $\kappa(a)(v-p)$, with $\kappa(a)=1/(\gamma(a)\sigma^2(a))$ the responsiveness of~\eqref{eq:intro-price}, the
weight of its valuation in the equilibrium price.

\begin{remark}[Without a gradient the dynamics need not settle]
\label{rem:gradient-no}
For the single holding studied here a utility always exists, since any smooth field of one variable is a
derivative. It can fail to exist for an agent whose state has more
than one coordinate, such as holdings in several assets, or a holding and a
valuation that move together. With holdings in several assets, for instance,
the agent has a reservation price $w^i$ for each asset $i$, and a utility exists
only if these are the partial derivatives of one worth, which requires
$\partial_iw^j=\partial_jw^i$, and generically this fails. When it fails, no function
exists whose ascent reproduces the behaviour, and there is no utility,
rational or behavioural. The agent can then trade around a closed loop
and end where it started. Without $U$ the dynamics has no energy to
descend, so neither the population nor the price need come to rest.
\end{remark}

\subsection[The dissipation of trading and where it vanishes]{The dissipation of trading and where it vanishes}
\label{sec:freeenergy}
\label{sec:flow}

At a price $p$, the first variation of the free energy $\Free_1$ of~\eqref{eq:F-def}, the marginal free energy
of a position, and, since $\partial_qU=w-p$ by~\eqref{eq:worthsplit}, its derivative in the holding are
\begin{equation}
  \frac{\delta\Free_1}{\delta\varrho}\;=\;-U+\theta\,(1+\log\varrho) ,
  \qquad
  \partial_q\frac{\delta\Free_1}{\delta\varrho}\;=\;-(w-p)+\theta\,\partial_q\log\varrho .
  \label{eq:F1var}
\end{equation}
Since $\varrho\,\partial_q\log\varrho=\partial_q\varrho$, the trading equation~\eqref{eq:intro-fp} takes the
\emph{free-energy form}
\begin{equation}
  \partial_t\varrho_t\;=\;\partial_q\Bigl(\varrho_t\,\partial_q\frac{\delta\Free_1}{\delta\varrho}\Bigr) ,
  \label{eq:intro-gradient}
\end{equation}
with $\delta\Free_1/\delta\varrho$ read at the current price $p_t$.

\begin{definition}[Boltzmann law at a price]
\label{def:equil-objects}
With the utility $U$ of \eqref{eq:worthsplit}, define for a price $p$ the
\emph{Boltzmann law at the price $p$} and its
\emph{partition function} $Z$
\[
  \widehat\varrho_p(q\mid v,a)\;=\;\frac{e^{U(q,p,v,a)/\theta}}{Z(p,v,a)} ,
  \qquad
  Z(p,v,a)\;=\;\int e^{U(q,p,v,a)/\theta}\dd q ,
\]
the holding law at which the pull of the utility towards the optimal
holding balances the spread of the private inference.
\end{definition}

\medskip
\noindent\textbf{(H2) Regular partition function.}\quad For every price $p$, the partition
function $Z(p,v,a)$ is finite on every fibre, and $\log Z(p,\cdot)$ and
$\E_{\widehat\varrho_p}[q\mid\cdot\,]$ are integrable against $\nu$.

\medskip

The regularity condition \textup{(H2)} asks that the utility fall fast enough at
large holdings for the Boltzmann law to exist, and that the valuations not be too
dispersed. In the CARA--Gaussian case, \eqref{eq:u-decomp} with $B\equiv0$, \textup{(H2)} holds under a
moment condition on the valuations, because
completing the square gives
\begin{equation}
  Z(p,v,a)=\sqrt{2\pi\theta\kappa(a)}\,e^{\kappa(a)(v-p)^2/(2\theta)} ,
  \qquad
  \E_{\widehat\varrho_p}[q\mid v,a]=\kappa(a)(v-p) ,
  \label{eq:Zcara}
\end{equation}
so $Z$ is finite. When $\kappa$ lies
between two positive constants, \textup{(H2)} therefore holds exactly when the
valuations have finite variance under $\nu$.

The \emph{trading dissipation} is defined as
\begin{equation}
  \mathcal D_\varrho\;:=\;\int\varrho\,\Bigl|\partial_q\frac{\delta\Free_1}{\delta\varrho}\Bigr|^{2}\,\nu ,
  \label{eq:Drho}
\end{equation}
the rate at which trading lowers the free energy, and it is non-negative,
since it integrates a square.

\begin{proposition}[Dissipation of trading]
\label{prop:trading}
Let the holding law move by the trading equation~\eqref{eq:intro-fp} at a
given price path $p_t$, with $t\mapsto\varrho_t$ differentiable and $\delta\Free_1/\delta\varrho$ and $\mathcal D_\varrho$
read at $p_t$, and assume decay at large holdings \textup{(H1)} and a regular
partition function \textup{(H2)}. Then the following hold at every instant.
\begin{enumerate}[label=\textup{(\roman*)}, leftmargin=*]
\item \textbf{(Dissipation.)} The first variation of the free energy satisfies
\begin{equation}
  \int\frac{\delta\Free_1}{\delta\varrho}\,\partial_t\varrho_t\,\nu\;=\;-\,\mathcal D_\varrho .
  \label{eq:tradeid}
\end{equation}
\item \textbf{(Zero dissipation.)} The trading dissipation vanishes exactly at the Boltzmann law
$\widehat\varrho_{p_t}$ of Definition~\ref{def:equil-objects} at the current price,
\begin{equation}
  \mathcal D_\varrho=0\quad\text{if and only if}\quad\varrho_t=\widehat\varrho_{p_t} .
  \label{eq:fixedrestI}
\end{equation}
\end{enumerate}
\end{proposition}

\begin{proof}
\emph{(i)} On each fibre insert the free-energy form~\eqref{eq:intro-gradient} and integrate by parts
in the holding,
\[
  \int\frac{\delta\Free_1}{\delta\varrho}\,
  \partial_q\Bigl(\varrho_t\,\partial_q\frac{\delta\Free_1}{\delta\varrho}\Bigr)\dd q
  \;=\;\Bigl[\varrho_t\,\frac{\delta\Free_1}{\delta\varrho}\,
  \partial_q\frac{\delta\Free_1}{\delta\varrho}\Bigr]_{q=-\infty}^{q=+\infty}
  \;-\;\int\varrho_t\,\Bigl|\partial_q\frac{\delta\Free_1}{\delta\varrho}\Bigr|^{2}\dd q .
\]
The bracket is the boundary term. By \eqref{eq:F1var} and the bounds of the
decay at large holdings \textup{(H1)} on the reservation price and on
$\partial_q\varrho_t/\varrho_t$, the derivative of the marginal free energy grows at
most polynomially, and so does the marginal free energy itself. The bracket is
$\varrho_t$ times these two, so it vanishes as $\varrho_t$ decays exponentially.
Integrating both sides against $\nu$ then gives \eqref{eq:tradeid}.

\emph{(ii)} By \eqref{eq:F1var} the flux of the free-energy form~\eqref{eq:intro-gradient} is
$\varrho_t\,\partial_q(\delta\Free_1/\delta\varrho)=\theta\,\partial_q\varrho_t-\varrho_t\,\partial_qU$.
The trading dissipation vanishes exactly when this flux vanishes on every
fibre, and the only normalised solution of
$\theta\,\partial_q\varrho=\varrho\,\partial_qU$ is the Boltzmann law at $p_t$ of
Definition~\ref{def:equil-objects}, which exists since $Z$ is finite by \textup{(H2)}.
\end{proof}

\begin{remark}[Trading as a steepest descent]
\label{rem:steepest}
At a fixed price $p$ the chain rule and Proposition~\ref{prop:trading}~(i) give
$\frac{d}{dt}\Free_1[\varrho_t](p)=-\mathcal D_\varrho\le0$, so the free energy decreases. In potential games
the expected potential plus the noise times the entropy rises along the noisy directional learning of
\citet{AndersonGoereeHolt2004}, the economic analogue of this decrease. The
trading equation~\eqref{eq:intro-fp} is then, on every
fibre, the Fokker--Planck equation of \citep{JordanKinderlehrerOtto1998}, so, under their conditions, it
is moreover a steepest descent of $\Free_1$ in the Wasserstein geometry of
optimal transport
\citep{Otto2001,AmbrosioGigliSavare2008}.
The CARA--Gaussian utility meets, up to an additive constant, the conditions of
\citep{JordanKinderlehrerOtto1998}.
\end{remark}

\subsection[Descent of the zero-cost free energy under clearing]{Descent of the zero-cost free energy under clearing}
\label{sec:constraint}

The price, however, is not given. Clearing~\eqref{eq:intro-clearing} sets it at every instant at the
value~\eqref{eq:pricemean}, so $p_t$ moves with the population, and so does the
free energy $\Free_1(p_t)$ of~\eqref{eq:F-def}. The price enters it only
through the cost of the holdings, $p\,\E_{\rho}[q]$, which equals
$p\bar s$ under clearing. Removing this
cost leaves the \emph{zero-cost free energy}, built from the worth alone and without the price,
\begin{equation}
  \Free_1^{\circ}[\varrho]\;:=\;\Free_1[\varrho](p)-p\,\E_{\rho}[q]
  \;=\;-\int W\,\varrho\,\nu\dd q\dd v\dd a+\theta\int\varrho\log\varrho\;\nu\dd q\dd v\dd a .
  \label{eq:F0-def}
\end{equation}

\begin{theorem}[Descent and rest under clearing]
\label{prop:cleardescent}
Let $(\varrho_t,p_t)$ solve the trading equation~\eqref{eq:intro-fp} and the clearing
condition~\eqref{eq:intro-clearing}, with $t\mapsto\varrho_t$ differentiable, and
assume decay at large holdings \textup{(H1)} and a regular partition function
\textup{(H2)}. Then the following
hold.
\begin{enumerate}[label=\textup{(\roman*)}, leftmargin=*]
\item \textbf{(Descent.)} Along the dynamics the zero-cost free energy decreases,
\begin{equation}
  \frac{d}{dt}\,\Free_1^{\circ}[\varrho_t]
  \;=\;-\,\mathcal D_\varrho\;\le\;0 ,
  \label{eq:cleardescent}
\end{equation}
with the trading dissipation $\mathcal D_\varrho$ of \eqref{eq:Drho} read
at $p_t$.
\item \textbf{(Rest points.)} The rest points are the Boltzmann laws
$\widehat\varrho_p$ at the clearing prices $p$, the prices at which
$\widehat\varrho_p$ satisfies the clearing condition~\eqref{eq:intro-clearing},
\begin{equation}
  \varrho=\widehat\varrho_p ,\qquad \E_{\rho}[q]=\bar s .
  \label{eq:clearrestI}
\end{equation}
\end{enumerate}
\end{theorem}

\begin{proof}
\emph{(i)} By the chain rule,
\[
  \frac{d}{dt}\,\Free_1^{\circ}[\varrho_t]
  =\int\frac{\delta\Free_1^{\circ}}{\delta\varrho}\,\partial_t\varrho_t\,\nu+\dot p_t\,\partial_p\Free_1^{\circ}
  =\int\frac{\delta\Free_1}{\delta\varrho}\,\partial_t\varrho_t\,\nu-p_t\,\frac{d}{dt}\E_{\rho_t}[q] ,
\]
where the second equality holds because $\Free_1^{\circ}$ does not depend on the price and
$\delta\Free_1^{\circ}/\delta\varrho=\delta\Free_1/\delta\varrho-p_tq$, with $\delta\Free_1/\delta\varrho$ read at $p_t$. The last
term vanishes because clearing holds $\E_{\rho_t}[q]$ at $\bar s$,
and the first is $-\mathcal D_\varrho$ by \eqref{eq:tradeid}.

\emph{(ii)} At a rest point the holding law does not move, so neither does
the price \eqref{eq:pricemean}, $p_t=p$, and $\mathcal D_\varrho=0$ by~\eqref{eq:tradeid}, so by Proposition~\ref{prop:trading}~(ii)
the holding law is the Boltzmann law $\widehat\varrho_p$, whose mean holding is finite by \textup{(H2)} and
which satisfies the
clearing condition. Conversely, let $\widehat\varrho_p$ satisfy the clearing
condition. By Definition~\ref{def:equil-objects} the flux $\theta\,\partial_q\widehat\varrho_p-\widehat\varrho_p\,\partial_qU$
vanishes at the price $p$, so the trading equation does not move $\widehat\varrho_p$, its mean holding does not move, and \eqref{eq:meanrate} gives $\int w\,\widehat\varrho_p\,\nu=p$, so the price
stays at $p$.
\end{proof}

\begin{remark}[Steepest descent under clearing]
\label{rem:steepestclearI}
Unlike trading at a fixed price, in Remark~\ref{rem:steepest}, under clearing the price couples
the fibres of all valuations and types. Theorem~\ref{prop:cleardescent} proves that
$\Free_1^{\circ}$ decreases, but not that the dynamics is the steepest descent of
$\Free_1^{\circ}$ restricted to the populations that clear, in the
Wasserstein geometry of Remark~\ref{rem:steepest}. When all traders
share one valuation and one type, \citet{EberleNiethammerSchlichting2017} show,
under conditions on the potential, that the equations are this steepest
descent. When they differ a rigorous result is open.
\end{remark}

\section[Existence and uniqueness of the equilibrium under clearing]{Existence and uniqueness of the equilibrium under clearing}
\label{sec:equilibrium}

By Section~\ref{sec:constraint} the dynamics can rest only at the Boltzmann
law at a price that clears, and these states are the equilibria of the
exogenous-valuation market. Section~\ref{sec:constraint} does not say how many
prices clear. There may be none, one or several, so under clearing neither the
existence nor the uniqueness of an equilibrium comes for free. Section~\ref{sec:demand} shows that the aggregate demand, the mean holding of the Boltzmann law at a
price, decreases strictly in the price, so at most one price makes it equal the supply, and one exists when the
supply is attainable. Section~\ref{sec:equil-theorem} concludes that there is
exactly one equilibrium, the unique minimiser of $\Free_1^{\circ}$ among the
populations that clear, and that it is a statistical equilibrium, in which the
holdings spread around the maximisers of the utility. In the CARA--Gaussian case it gives the
price in closed form~\eqref{eq:intro-price}.

\subsection[The demand curve]{The demand curve}
\label{sec:demand}

The \emph{aggregate demand} at the price $p$ is
the mean holding of the market at the Boltzmann laws of
Definition~\ref{def:equil-objects},
\begin{equation}
  \E_{\widehat\rho_p}[q]\;=\;\int \E_{\widehat\varrho_p}[\,q\mid v,a\,]\,\nu(v,a)\dd v\dd a ,
  \qquad \widehat\rho_p=\widehat\varrho_p\,\nu .
  \label{eq:aggdemand}
\end{equation}
It is the amount the market would hold if the price stayed at $p$,
since then the holding law can rest only at $\widehat\varrho_p$, by
Proposition~\ref{prop:trading}. In the CARA--Gaussian case of Section~\ref{sec:gradient-yes} the law
$\widehat\varrho_p$ is Gaussian on each fibre, with the mean $\E_{\widehat\varrho_p}[q\mid v,a]=\kappa(a)(v-p)$
of~\eqref{eq:Zcara}. This mean is the maximiser of $U$, so the aggregate demand $\int\kappa(a)(v-p)\,\nu$ is the sum of the optimal
holdings at every temperature, each the demand of a CARA--Gaussian investor in \citep{Lintner1969}. For a general utility this holds only as $\theta\to0$,
when $\widehat\varrho_p$ concentrates on the maximisers of $U$.

\begin{lemma}[The demand curve]
\label{lem:expfam}
Assume a regular partition function \textup{(H2)}. Then on every fibre $\E_{\widehat\varrho_p}[q\mid v,a]$ is
differentiable in $p$, with
\begin{equation}
  \frac{\partial}{\partial p}\,\E_{\widehat\varrho_p}[q\mid v,a]
  \;=\; -\,\frac{1}{\theta}\,\Var_{\widehat\varrho_p}[q\mid v,a]\;<\;0,
  \label{eq:demandlaw}
\end{equation}
and the aggregate demand decreases strictly in $p$.
\end{lemma}

\begin{proof}
Since $Z(p)=\int e^{-pq/\theta}\,e^{W/\theta}\dd q$ is the
Laplace transform of $e^{W/\theta}$ at $p/\theta$, finite at every price
by the regular partition function \textup{(H2)}, it may be differentiated under the integral.
Differentiating it gives
$\partial_p\log Z=-\theta^{-1}\E_{\widehat\varrho_p}[q]$. A second differentiation
gives $\partial_p^2\log Z=\theta^{-2}\Var_{\widehat\varrho_p}[q]$, and combining the
two, $\partial_p\E_{\widehat\varrho_p}[q]=-\theta\,\partial_p^2\log Z
=-\theta^{-1}\Var_{\widehat\varrho_p}[q]$, which is negative, since
$\widehat\varrho_p=e^{U/\theta}/Z$ is positive at every holding and so has a
positive variance. For $p_1<p_2$ therefore
$\E_{\widehat\varrho_{p_2}}[q\mid v,a]<\E_{\widehat\varrho_{p_1}}[q\mid v,a]$ on every
fibre, and integrating against the valuation--type law $\nu$ gives the strict
decrease of the aggregate demand.
\end{proof}

\medskip
\noindent\textbf{(H3) Attainable supply.}\quad The supply is \emph{attainable}, that
is, $\bar s$ lies in the range of the aggregate demand $p\mapsto\E_{\widehat\rho_p}[q]$
on $(0,\infty)$.

\medskip

The attainability condition \textup{(H3)} is what makes the clearing price
positive, as it must be for an asset. By Lemma~\ref{lem:expfam} the aggregate demand slopes down, a law of
demand derived rather than assumed, and in the CARA--Gaussian case it is the straight line
$\int\kappa(a)(v-p)\,\nu$, so \textup{(H3)} reads $\bar s<\int\kappa(a)\,v\,\nu$, the demand at a zero price. This
demand is finite because the Gaussian payoff can be negative, so even a free asset exposes a risk-averse agent
to losses. With identical agents the price
\eqref{eq:intro-price} is $p_*=v-\gamma\sigma^2\bar s$, so \textup{(H3)} says that the
risk premium $\gamma\sigma^2\bar s$ is smaller than the valuation $v$. When it fails, the model gives
$p_*\le0$, but a real asset never pays a negative amount, so at such a price everyone would want an unlimited
amount of it, and the market could not clear.

\subsection[The equilibrium as a minimiser under clearing]{The equilibrium as a minimiser under clearing}
\label{sec:equil-theorem}

Clearing couples the fibres through the price. The trading
equation~\eqref{eq:intro-fp} keeps every fibre normalised, because it is in
divergence form, and the clearing condition~\eqref{eq:intro-clearing} keeps
the mean holding at the supply. The holding law therefore stays in the \emph{constraint set}
of probability laws on every fibre with mean holding $\bar s$,
\begin{equation}
\mathcal{C} \;:=\;
\Bigl\{\,\varrho\ge0 \;:\;
\textstyle\int\varrho(q\mid v,a)\dd q=1 \ \text{for each }(v,a),
\quad
\E_{\rho}[q]=\bar s \,\Bigr\}.
\label{eq:Aset}
\end{equation}
Attaching the clearing constraint to $\Free_1^{\circ}$ with a Lagrange multiplier $p$
gives
\begin{equation}
  \Free_1^{\circ}[\varrho]\;+\;p\,\bigl(\E_{\rho}[q]-\bar s\bigr)
  \;=\;\Free_1[\varrho](p)\;-\;p\,\bar s ,
  \label{eq:lagrangian}
\end{equation}
whose variation in $\varrho$ is that of $\Free_1(p)$.

\begin{theorem}[Equilibrium of the exogenous-valuation market]
\label{thm:equilibrium}
Assume decay at large holdings \textup{(H1)}, a regular partition function \textup{(H2)}
and an attainable supply \textup{(H3)}, and let the holding law move by the trading equation~\eqref{eq:intro-fp}
with the clearing condition~\eqref{eq:intro-clearing}. Then the
following hold.
\begin{enumerate}[label=\textup{(\roman*)}, leftmargin=*]
\item \textbf{(Clearing price.)} There is exactly one positive price $p_*$ at which the aggregate demand
equals the supply,
\begin{equation}
  \E_{\widehat\rho_{p_*}}[q]=\bar s .
  \label{eq:equilpriceI}
\end{equation}
\item \textbf{(Boltzmann law.)} The dynamics has exactly one rest point at a positive price, the equilibrium holding
law $\varrho_*$. It is the Boltzmann law~\eqref{eq:intro-boltzmann} at the price $p_*$ of (i), and the
unique minimiser of the zero-cost free energy $\Free_1^{\circ}$ on the constraint set $\mathcal C$, where $p_*$ is
the Lagrange multiplier of the clearing constraint,
\begin{equation}
  \varrho_*=\widehat\varrho_{p_*} ,\qquad \Free_1^{\circ}[\varrho_*]=\min_{\mathcal C}\Free_1^{\circ} .
  \label{eq:equilI}
\end{equation}
\end{enumerate}
\end{theorem}

\begin{proof}
\emph{(i)} By Lemma~\ref{lem:expfam} the
aggregate demand decreases strictly in the price, so the price $p_*>0$ at which it equals $\bar s$,
which exists since the supply is attainable \textup{(H3)}, is unique.

\emph{(ii)} Let $\varrho_*:=\widehat\varrho_{p_*}$ be the
Boltzmann law of Definition~\ref{def:equil-objects} at the price $p_*$ of (i). By
Theorem~\ref{prop:cleardescent}~(ii) the rest points of the dynamics are the
Boltzmann laws at the clearing prices, so $\varrho_*$ is the only one at a positive price. It is
normalised on every fibre and clears by the choice of $p_*$, so
$\varrho_*\in\mathcal C$. By~\eqref{eq:lagrangian} at $p=p_*$, on $\mathcal C$ the energy
$\Free_1^{\circ}$ differs from $\Free_1[\,\cdot\,](p_*)$ by the constant $p_*\bar s$.
At every price $p$, by Definition~\ref{def:equil-objects},
$-U=-\theta\log\widehat\varrho_p-\theta\log Z(p,v,a)$ on every fibre, and
substituting this into \eqref{eq:F-def} gives
\begin{equation}
  \Free_1[\varrho](p)
  \;=\;\theta\!\int\mathrm{KL}\bigl(\varrho(\cdot\mid v,a)\,\|\,\widehat\varrho_p(\cdot\mid v,a)\bigr)\nu\dd v\dd a
  \;-\;\theta\!\int\log Z(p,v,a)\,\nu\dd v\dd a ,
  \label{eq:KL}
\end{equation}
where $\mathrm{KL}(\varrho\,\|\,\widehat\varrho_p)=\int\varrho\log(\varrho/\widehat\varrho_p)\dd q$
is the relative entropy. The second term is finite by \textup{(H2)} and does not depend on
$\varrho$. By Gibbs' inequality the relative entropy is non-negative and
vanishes only at $\varrho=\widehat\varrho_p$, so $\widehat\varrho_p$ is the unique
minimiser of $\Free_1[\,\cdot\,](p)$. At $p=p_*$ this minimiser is $\varrho_*$, and
$\varrho_*\in\mathcal C$, so $\varrho_*$ is the unique minimiser of
$\Free_1^{\circ}$ on $\mathcal C$.

At $p=p_*$ the right side of~\eqref{eq:lagrangian} is
$\Free_1[\varrho](p_*)-p_*\bar s$, so by \eqref{eq:F1var} and
Definition~\ref{def:equil-objects} its first variation at $\varrho_*$ is
$-U(q,p_*,v,a)+\theta(1+\log\varrho_*)=\theta\bigl(1-\log Z(p_*,v,a)\bigr)$,
which is constant on each fibre. This is the stationarity condition
under the fibre normalisation, so $\varrho_*$ is a critical point of~\eqref{eq:lagrangian}, with $p_*$ the Lagrange multiplier of
clearing.
\end{proof}

Let type $a$ carry a valuation law
$\mu(v\mid a)$ with mean
\begin{equation}
  \tv(a)\;:=\;\int v\,\mu(v\mid a)\dd v
  \label{eq:typemean}
\end{equation}
and a responsiveness $\kappa(a)$. In the CARA--Gaussian case the demand $\kappa(a)(v-p)$ of a fibre, the
mean~\eqref{eq:Zcara} of the Boltzmann law, is linear in $v$, so it sees each type only through its mean $\tv(a)$. By
Theorem~\ref{thm:equilibrium}~(i) the aggregate demand $\int\kappa(a)(v-p)\,\nu$ equals $\bar s$ at $p_*$, and
integrating against $\nu=\mu\,n$ of~\eqref{eq:nu-rho} turns this clearing condition into
\begin{equation}
  \int_A\kappa(a)\,\bigl(\tv(a)-p_*\bigr)\,n(a)\dd a\;=\;\bar s .
  \label{eq:clearfinite}
\end{equation}
Since the Boltzmann law at $p_*$ is normalised on every fibre, the integrals against $\rho_*$
in~\eqref{eq:intro-price} reduce to these integrals against $n$, so the solution of~\eqref{eq:clearfinite} is the
price~\eqref{eq:intro-price}. In~\eqref{eq:clearfinite} the valuation laws enter only through their means, and the
temperature does not enter. The exponent $U(q,p_*,v,a)/\theta$ of the Boltzmann law is quadratic in $q$, so this
law is Gaussian, with the mean of~\eqref{eq:Zcara} and the variance $\theta\kappa(a)$.

\begin{corollary}[The CARA--Gaussian case]
\label{cor:finite}
In the CARA--Gaussian case the following hold.
\begin{enumerate}[label=\textup{(\roman*)}, leftmargin=*]
\item \textbf{(Clearing price.)} The clearing price $p_*$ of Theorem~\ref{thm:equilibrium}~(i) is the
price~\eqref{eq:intro-price}, the responsiveness-weighted average valuation, discounted by the supply. It depends on
the valuation laws only through their means $\tv(a)$, and not on the temperature $\theta$.
\item \textbf{(Boltzmann law.)} The equilibrium holding law $\varrho_*$ of Theorem~\ref{thm:equilibrium}~(ii) is
the Gaussian $\mathcal N\bigl(\kappa(a)(v-p_*),\theta\kappa(a)\bigr)$ on each fibre.
\end{enumerate}
\end{corollary}

Although the spread of valuations within a type does not move the price, it still
shapes the Boltzmann population $\rho_*$. The private inference spreads the holdings around the
mean--variance holdings, and as $\theta\to0$ the Boltzmann law of Theorem~\ref{thm:equilibrium}~(ii) concentrates on
them.

\begin{remark}[Analogues of the equilibrium]
\label{rem:equilanalogues}
The Boltzmann law of Theorem~\ref{thm:equilibrium}~(ii) is the analogue of the logit at which the noisy
directional learning of \citep{AndersonGoereeHolt2004} rests. They show that
the distribution of such decisions obeys a Fokker--Planck equation, and their
logit, a continuous version of the quantal response equilibrium of \citet{McKelveyPalfrey1995}, is a density proportional to the exponential
of the payoff over the noise. Its form is also the analogue of the
Gibbs measure that \citet{BHW2005} obtain as the Large Type Limit of the logit
choice of \citep{BrockHommes1998}, with intensity of choice $1/\theta$, which
measures how sharply an agent discriminates between the alternatives it
evaluates. The analogue of their limiting distribution of strategy choices is
here the resting state of a free-energy descent.
\end{remark}

\part[The endogenous-valuation market]{The endogenous-valuation market}
\label{part:two}

\section[Extending the free energy to endogenous valuations]{Extending the free energy to endogenous valuations}
\label{sec:typechannel}

Part~\ref{part:one} took the valuation--type law $\nu$ as given, began with the motion of the traders and found
the free energy of trading. Part~\ref{part:two} reverses the order. It writes the free energy first, and then lets
the type law move, so that the valuation--type law $\nu=\mu\,n$ moves with it. Section~\ref{sec:Fmaster} writes one free energy for the
whole population, which adds to the free energy of Part~\ref{part:one} three pulls on valuations, towards the
price, towards the fundamental, and towards the crowd. Section~\ref{sec:collapseF2}
freezes the valuation law, which leaves the free energy of this part's market, where
agents trade and change type. Freezing the type
law as well recovers the free energy of Part~\ref{part:one}, so
Part~\ref{part:one} is the case of Part~\ref{part:two} in which only the
holdings move.

\subsection[The general free energy with pulls on valuations]{The general free energy with pulls on valuations}
\label{sec:Fmaster}

The free energy balances utility against entropy, as in
Part~\ref{part:one}, and adds the three pulls on valuations, each entering with its own weight,
\begin{equation}
  \begin{aligned}
  \Free[\rho](p)\;=\;
  &\underbrace{\int(-U)\,\rho}_{\text{trading utility}}
  \;+\;\underbrace{\tfrac12\!\int c(a)\bigl(v-\Phi(p,a)\bigr)^2\rho}_{\text{chartist (price)}}
  \;+\;\underbrace{\tfrac12\!\int \iota(a)\bigl(v-f(a)\bigr)^2\rho}_{\text{fundamental (information)}}\\[2pt]
  &\;+\;\underbrace{\tfrac{h}{2}\!\iint \mathcal K(v-v')\,\rho\,\rho'}_{\text{herd (contagion)}}
  \;+\;\underbrace{\theta\!\int\rho\log\rho}_{\text{entropy}} ,
  \end{aligned}
  \label{eq:Fmaster}
\end{equation}
where the single integrals run over $(q,v,a)$ and the double one runs over
two independent such points, $(q,v,a)$ and $(q',v',a')$, and
$\rho'=\rho(q',v',a')$ is the density at the second one. The weights are non-negative,
\begin{equation}
  c(a),\,\iota(a)\;\ge\;0,\qquad h\;\ge\;0\ \ \text{constant in }a ,
  \label{eq:weightnorm}
\end{equation}
and the sum $c(a)+\iota(a)+h$ is the type's \emph{conviction},
the total weight it puts on the three anchors. The trading utility is the
one of Part~\ref{part:one}, and the entropy term, minus the Boltzmann entropy
times the same temperature $\theta$, now spreads valuations and types as well as
holdings around their optima. The three pulls act as follows.

\emph{The chartist term} carries the price into valuations. With the chartist weight
$c(a)\ge0$ the valuation of an agent of type $a$ is drawn towards the
\emph{chartist target} $\Phi(p,a)=\E[\text{payoff}\mid\text{price }p]$, the price part of the posterior of
Remark~\ref{rem:valuation}, as an uninformed trader of \citep{GrossmanStiglitz1980} reads it in the observed
price. A chartist loads $c(a)$. The linear case $\Phi(p,a)=p$ is the unmodified
chartist, for whom the expected payoff is the price itself. The target depends on the current price only.

\emph{The fundamental (information) term} ties the market to reality. With
the fundamental weight $\iota(a)\ge0$ the valuation of an agent of type $a$ is drawn towards the
\emph{fundamental value} $f(a)$. This can be a common objective value $f(a)\equiv f$, or
$f(a)=\E[\text{payoff}\mid\text{signal of }a]$, the signal part of the posterior of Remark~\ref{rem:valuation},
as an informed trader of \citep{Grossman1976,GrossmanStiglitz1980,Hellwig1980} reads it in its private signal. It is not an
unobservable ``true price'', though it may reflect the discounted earnings
the asset actually produces. It is the information beyond the common price
that an informed agent brings to bear, and it is the only anchor originating
outside the market. A fundamentalist loads $\iota(a)$.

\emph{The herd (contagion) term} is the pull of the crowd, and it is the one
pairwise energy. The term penalises, through a symmetric \emph{influence kernel}
$\mathcal K$, the aggregate disagreement, which is small when
valuations cluster and large when they scatter. The herd force is the
gradient of this term only if the influence is \emph{mutual},
which requires $\mathcal K$ even and the herd weight $h$ common, so that the pull of
one valuation on another equals the pull of the second on the first. This is why $h$ does
not depend on the type, and why the paper excludes a guru, who influences
others without being influenced. The herd pull is the analogue of the conformity term of
\citep{BrockDurlauf2001}, a quadratic pull of each agent's choice towards the mean choice it expects of the
others.

\begin{remark}[A chartist target that reads past prices]
\label{rem:pathchartist}
In real markets the chartist target reads the price's past, so it is properly a functional of the price path, such as the moving
average $\Phi_t=r\!\int_{-\infty}^t e^{-r(t-s)}p_s\dd s$ of rate $r>0$.
This costs only one more state variable. Writing
$\Phi_t=re^{-rt}\!\int_{-\infty}^te^{rs}p_s\dd s$ and differentiating gives $\dot\Phi_t=r(p_t-\Phi_t)$, and the market with this target
is Markovian in the population and $\Phi$. At rest $\Phi=p$, so its equilibria are those of the
target that reads the current price, studied here. We keep the memoryless reading, the limit
in which the average tracks the current price. The motion of the market with the average is open.
\end{remark}

\subsection[Freezing the valuation law lets traders switch type]{Freezing the valuation law lets traders switch type}
\label{sec:collapseF2}

The population factors as in \eqref{eq:intro-factors} into the holding law,
the valuation law and the type law. From here on the valuation law is frozen, $\mu_t=\mu$ at every time $t$, so
of the three components only the holding law $\varrho_t$ and the type law
$n_t$ move. An agent inherits its valuation
from its current type, drawn from
$\mu(\cdot\mid a)$, and when it switches to a type $a'$ its valuation is
redrawn from $\mu(\cdot\mid a')$, so an agent changes its mind only by
changing its type. A type is then a way of reading the asset, with its own
valuation law and its own weights on the three anchors. The mean $\tv(a)$ of its
valuation law, defined in \eqref{eq:typemean}, is the \emph{type-mean valuation},
the central view of type $a$, and its average over the type law is the
\emph{grand-mean valuation}
\begin{equation}
  \bar v[n]\;:=\;\int_A \tv(a)\,n(a)\dd a ,
  \label{eq:meanval}
\end{equation}
the average view of the crowd. The valuation--type law $\nu=\mu\,n$ of~\eqref{eq:nu-rho}, the exogenous input of
Part~\ref{part:one}, now moves with the type law.

The herd reads the valuations of two agents at once, so its reduction
needs the kernel. From here on we fix the quadratic prototype
\begin{equation}
  \mathcal K(v-v')\;=\;\tfrac12\,(v-v')^2 .
  \label{eq:quadK}
\end{equation}
The next theorem shows that, with this kernel and the valuation law
frozen, the free energy \eqref{eq:Fmaster} reduces to a free energy of the
endogenous pair $\bigl(\varrho(q\mid v,a),\,n(a)\bigr)$ alone. At a price
$p$ this \emph{endogenous-type free energy} is
\begin{equation}
  \begin{aligned}
  \Free_2[\varrho,n](p)\;=\;
  &\underbrace{\Free_1[\varrho](p)}_{\text{trading}\ (\nu=\mu\,n)}
  \;+\;\underbrace{\tfrac12\!\int_A\! c(a)\bigl(\tv(a)-\Phi(p,a)\bigr)^2 n(a)\dd a}_{\text{chartist (price)}}\\[2pt]
  &+\;\underbrace{\tfrac12\!\int_A\! \iota(a)\bigl(\tv(a)-f(a)\bigr)^2 n(a)\dd a}_{\text{fundamental (information)}}
  \;+\;\underbrace{\tfrac{h}{2}\!\int_A\bigl(\tv(a)-\bar v[n]\bigr)^2 n(a)\dd a}_{\text{herd (contagion)}}\\[2pt]
  &+\;\underbrace{\theta\!\int_A n(a)\log n(a)\dd a}_{\text{type entropy}}
  \;+\;\underbrace{\int_A\bigl[-\,\theta S_\mu(a)+\tfrac12\bigl(c(a)+\iota(a)+h\bigr)\Var_\mu(v\mid a)\bigr]n(a)\dd a}_{\text{frozen valuation law}} ,
  \end{aligned}
  \label{eq:Ftype}
\end{equation}
where $\Free_1$ is the free energy \eqref{eq:F-def} read at $\nu=\mu\,n$,
\[
  S_\mu(a)\;:=\;-\int\mu(v\mid a)\log\mu(v\mid a)\dd v
\]
is the entropy of the
valuation law of type $a$, and $\Var_\mu(v\mid a)$ its variance, both finite.
\begin{theorem}[First freezing: reduction to $\Free_2$]
\label{prop:reduction}
Let the influence kernel be the quadratic kernel~\eqref{eq:quadK}, the weights be non-negative~\eqref{eq:weightnorm}, and the valuation law $\mu$ be frozen. Then the free
energy \eqref{eq:Fmaster} of the population $\rho=\varrho\,\mu\,n$ equals the
endogenous-type free energy \eqref{eq:Ftype},
\begin{equation}
  \Free[\rho](p)\;=\;\Free_2[\varrho,n](p) ,
  \label{eq:reduction}
\end{equation}
so at every price, minimising $\Free$ over the population and minimising
$\Free_2$ over the pair $(\varrho,n)$ are the same problem, with the same
minimisers and the same first variations in $\varrho$ and $n$, and the clearing
condition reads the same on both sides.
\end{theorem}

\begin{proof}
We substitute $\rho=\varrho\,\mu\,n$ into each of the
five terms of \eqref{eq:Fmaster} and integrate the valuation out. Every step
uses only the fibrewise normalisations $\int\varrho(q\mid v,a)\dd q=1$,
$\int\mu(v\mid a)\dd v=1$, and $\int n(a)\dd a=1$ of the three laws.

\emph{Chartist and fundamental.} Both potentials depend on $(v,a)$ but not
on the holding, so the holding law integrates out of the population,
$\int\varrho\dd q=1$, and the weights $c(a)$, $\iota(a)$ and the targets
$\Phi(p,a)$, $f(a)$, being functions of the type alone, pass through the
integral over $v$. For the chartist term this leaves
\[
  \tfrac12\!\int c(a)\bigl(v-\Phi(p,a)\bigr)^2\rho
  \;=\;\tfrac12\!\int_A c(a)\Bigl[\int\bigl(v-\Phi(p,a)\bigr)^2\mu(v\mid a)\dd v\Bigr]n(a)\dd a .
\]
The inner integral is computed by centring the valuation at the type-mean
valuation. For any fixed number $x$ expand
$(v-x)^2=\bigl((v-\tv(a))+(\tv(a)-x)\bigr)^2$ and integrate against
$\mu(\cdot\mid a)$. The cross term equals
$2(\tv(a)-x)\int(v-\tv(a))\,\mu(v\mid a)\dd v=0$ by the definition
\eqref{eq:typemean} of the type-mean valuation, and the other two terms give
the mean-square decomposition
\begin{equation}
  \int(v-x)^2\mu(v\mid a)\dd v
  \;=\;\bigl(\tv(a)-x\bigr)^2+\Var_\mu(v\mid a) .
  \label{eq:var-split}
\end{equation}
Reading \eqref{eq:var-split} at $x=\Phi(p,a)$ and at $x=f(a)$,
\[
  \tfrac12\!\int c(a)\bigl(v-\Phi(p,a)\bigr)^2\rho
  \;=\;\tfrac12\!\int_A c(a)\bigl(\tv(a)-\Phi(p,a)\bigr)^2 n\dd a
  \;+\;\tfrac12\!\int_A c(a)\,\Var_\mu(v\mid a)\,n\dd a ,
\]
and the same identity holds with $\iota(a)$ and $f(a)$ in place of $c(a)$ and
$\Phi(p,a)$. The first pieces are the chartist and fundamental terms of
\eqref{eq:Ftype}. The variance pieces are the $c(a)$ and $\iota(a)$ parts
of the term of the frozen valuation law in \eqref{eq:Ftype}.

\emph{Herd.} The influence kernel carries no holding, so $\int\varrho\dd q=1$
in each of the two independent factors, and integrating out $q$ and $q'$
turns $\rho\,\rho'$ into $\nu\,\nu'$, with $\nu'=\nu(v',a')$. The mean of $\nu$
is the grand-mean valuation,
$\int v\,\nu=\int_A\tv(a)\,n(a)\dd a=\bar v[n]$ by \eqref{eq:typemean} and
\eqref{eq:meanval}. With the quadratic kernel~\eqref{eq:quadK}, centring both valuations
at $\bar v[n]$ and expanding the square,
\[
  \tfrac h2\!\iint\mathcal K(v-v')\,\rho\,\rho'
  \;=\;\tfrac h4\Bigl[\,2\!\int(v-\bar v[n])^2\,\nu\;-\;2\Bigl(\int(v-\bar v[n])\,\nu\Bigr)^2\,\Bigr]
  \;=\;\tfrac h2\!\int(v-\bar v[n])^2\,\nu ,
\]
since $\nu$ and $\nu'$ have mass one and $\int(v-\bar v[n])\,\nu=0$. On each
type, \eqref{eq:var-split} at $x=\bar v[n]$ gives
$\int(v-\bar v[n])^2\mu(v\mid a)\dd v=(\tv(a)-\bar v[n])^2+\Var_\mu(v\mid a)$,
and integrating against $n$ gives
\begin{equation}
  \tfrac{h}{2}\!\iint \mathcal K(v-v')\,\rho\,\rho'
  \;=\;\tfrac{h}{2}\!\int_A\bigl(\tv(a)-\bar v[n]\bigr)^2 n(a)\dd a
  \;+\;\tfrac{h}{2}\!\int_A \Var_\mu(v\mid a)\,n(a)\dd a .
  \label{eq:herd-split}
\end{equation}
The first piece is the herd term of \eqref{eq:Ftype}. The variance piece
is the $h$ part of the term of the frozen valuation law.

\emph{Entropy.} Since $\rho=\varrho\,\mu\,n$, the logarithm
splits, $\log\rho=\log\varrho+\log\mu+\log n$. Insert this into
$\theta\int\rho\log\rho$. In each summand the normalisations remove the
integrals over the variables that the logarithm does not contain, and
\[
  \theta\!\int\rho\log\rho
  \;=\;\underbrace{\theta\!\int_A n\Bigl[\iint\varrho\log\varrho\;\mu\dd q\dd v\Bigr]\dd a}_{\text{holding entropy}}
  \;-\;\underbrace{\theta\!\int_A n\,S_\mu\dd a}_{\text{valuation entropy}}
  \;+\;\underbrace{\theta\!\int_A n\log n\dd a}_{\text{type entropy}} .
\]

\emph{Collecting.} Since $\mu\,n=\nu$ by~\eqref{eq:nu-rho}, the utility piece is $\int(-U)\,\rho=-\int U\,\varrho\,\nu$, and with the holding entropy it forms the trading term $\Free_1[\varrho](p)$ of \eqref{eq:F-def}. The
three variance pieces add to
\[
  \tfrac12\!\int_A\bigl(c(a)+\iota(a)+h\bigr)\Var_\mu(v\mid a)\,n(a)\dd a ,
\]
which together with the valuation entropy $-\theta\int_A n\,S_\mu\dd a$ is
the term of the frozen valuation law in \eqref{eq:Ftype}. This proves
\eqref{eq:reduction}.

\emph{Equivalence of the two minimisations.} At frozen $\mu$ the map
$(\varrho,n)\mapsto\rho=\varrho\,\mu\,n$ maps the
pairs that satisfy the normalisations above onto the populations
whose valuation law is $\mu$. Two pairs with the same image
differ only on fibres of zero mass, which neither functional sees,
and clearing reads the same on both sides, since
$\E_{\rho}[q]=\int_A n\iint q\,\varrho\,\mu\dd q\dd v\dd a$. The two
minimisations are therefore the same problem and select the same price,
and since \eqref{eq:reduction} is an identity of functionals, their first
variations in $\varrho$ and $n$ coincide.
\end{proof}

\begin{remark}[A general influence kernel]
\label{rem:generalkernel}
For an arbitrary even kernel $\mathcal K$ in place of the quadratic kernel~\eqref{eq:quadK}, the
two valuations cannot be separated, and the herd reduces instead to a pairwise
energy over types carried by the \emph{type-disagreement kernel}
\[
  \widehat{\mathcal K}(a,a')\;:=\;\iint \mathcal K(v-v')\,\mu(v\mid a)\,\mu(v'\mid a')\dd v\dd v' ,
\]
the expected disagreement between a random agent of type $a$
and one of type $a'$. Theorem~\ref{prop:reduction} and its proof go
through unchanged with the herd term of \eqref{eq:Ftype}, together with
the part of the term of the frozen valuation law that carries the herd weight $h$, replaced by
$\tfrac h2\iint_{A\times A}\widehat{\mathcal K}(a,a')\,n(a)\,n(a')\dd a\dd a'$. With the quadratic kernel~\eqref{eq:quadK} this pairwise energy is~\eqref{eq:herd-split}, in which each type
sees the others only through the grand-mean valuation $\bar v[n]$.
\end{remark}

By the proof of Theorem~\ref{prop:reduction} the entropy splits into
the entropies of the holding law, the valuation law and the type law, and each
part could carry its own temperature. For the sake of simplicity we take one temperature for all
three, so that the entropy remains that of the whole population, as in
Part~\ref{part:one}.

\begin{remark}[The pulls as a forecasting rule]
\label{rem:forecast}
When the conviction $c(a)+\iota(a)+h$ is positive, the three pulls of
\eqref{eq:Ftype} add up, apart from terms free of $\tv(a)$, to a single pull on
$\tv(a)$ with the conviction as its weight, towards
\[
  v^*(a)\;=\;\frac{c(a)\,\Phi(p,a)+\iota(a)\,f(a)+h\,\bar v[n]}{c(a)+\iota(a)+h} .
\]
This is the weighted average of the price signal, the fundamental, and the
grand-mean valuation. Without the herd it has the form of the forecast of the portfolio managers of
\citep{FrankelFroot1986}, a weighted average of the chartist and fundamentalist forecasts, although their weight
moves with past performance. It is also a posterior mean, with the weights as the
precisions of Gaussian signals and the conviction as its precision, and the
weights are left un-normalised to keep the heterogeneity in precision of
\citep{Hellwig1980}.
\end{remark}

Freeze the type law as well, so that the entire valuation--type law
$\nu$ of~\eqref{eq:nu-rho} is frozen. This is the
Part~\ref{part:one} regime, in which only the holdings move. By Theorem~\ref{prop:reduction} the free energy is
then $\Free_2$, and only its trading term contains the holding law. By~\eqref{eq:F-def} this term is
$\Free_1[\varrho](p)$ at the valuation--type law $\nu=\mu\,n$, which with $\mu$ and $n$ frozen is a datum, exactly
the exogenous input of Part~\ref{part:one}. The remaining five terms of~\eqref{eq:Ftype} are integrals over types of
quantities built from $\tv$, $\Phi$, $f$, $\bar v$, $S_\mu$, $\Var_\mu$ and $n$ alone, so their sum $R[n](p)$ does
not vary with the holding law, and the variation of $\Free_2$ in $\varrho$ is~\eqref{eq:F1var}. Clearing on the
population agrees with the clearing of Part~\ref{part:one} on the holding law, since $\E_{\rho}[q]=\int
q\,\varrho\,\nu$ for $\rho=\varrho\,\mu\,n$, so the two select the same price $p_*$ and the same Boltzmann
law~\eqref{eq:intro-boltzmann}.
\begin{corollary}[Second freezing: reduction to $\Free_1$]
\label{prop:F2toF1}
Under the hypotheses of Theorem~\ref{prop:reduction}, let the type law $n$ be frozen as
well. Then the free energy \eqref{eq:Fmaster} of the population $\rho=\varrho\,\mu\,n$ is the free energy \eqref{eq:F-def} of
Part~\ref{part:one} at the valuation--type law $\nu=\mu\,n$ plus the sum
$R[n](p)$ of the other five terms of \eqref{eq:Ftype},
\begin{equation}
  \Free[\rho](p)\;=\;\Free_2[\varrho,n](p)\;=\;\Free_1[\varrho](p)\;+\;R[n](p),
  \qquad
  \frac{\delta R}{\delta\varrho}\equiv0,
  \label{eq:F2toF1}
\end{equation}
so at every price, minimising $\Free$ and minimising $\Free_1$ over the
holding law are the same problem, with the same minimisers and the same first
variation in $\varrho$, and the clearing condition reads the same on both sides.
\end{corollary}

\section[Trading and migration from the free energy]{Trading and migration from the free energy}
\label{sec:geometry}

We now present the dynamics of the holdings and the types from the free energy of
Section~\ref{sec:collapseF2}. At a given price, $\Free_2$ is a functional of the holding law
$\varrho$ and the type law $n$, and its first variation in each is a field,
which says how $\Free_2$ changes when an agent moves. A holding changes continuously, so the holding law
moves down the field, which gives back the trading of Part~\ref{part:one}.

Hereafter the type space $A$ is a finite set of camps, so a type changes by a jump and agents migrate between
camps. The type law is then a point of the simplex of laws on $A$,
\begin{equation}
  \ProbSp(A)\;:=\;\Bigl\{n\ge0:\ \sum_{a\in A}n(a)=1\Bigr\} .
  \label{eq:simplex}
\end{equation}
An integral against the valuation--type law is
$\int f\,\nu\dd v\dd a=\sum_a n(a)\int f(v,a)\,\mu(v\mid a)\dd v$, and we use both forms.

Sections~\ref{sec:typefield} and~\ref{sec:twogeom} derive the migration equation for a given price path and a
given holding law. Section~\ref{sec:typefield} computes the field
on the type law and shows that its critical points are the logit fixed points,
and Section~\ref{sec:twogeom} finds the rates at which agents leave one camp
for another, computes the rate at which migration dissipates $\Free_2$, and shows that the dissipation vanishes
only at the logit fixed points.
Section~\ref{sec:movingprice} then puts together the full dynamics, the trading equation~\eqref{eq:intro-fp},
the migration equation~\eqref{eq:flowtype-a} and the clearing condition~\eqref{eq:intro-clearing}. We show that,
as in Part~\ref{part:one}, the price is the multiplier of the clearing constraint, that the dynamics can rest only at
the Boltzmann law and a logit fixed point at a clearing price, and that without chasing of the price it decreases
the zero-cost free energy $\Free_2^{\circ}$.

\subsection[The logit fixed point that the free energy determines]{The logit fixed point that the free energy determines}
\label{sec:typefield}

Since $\nu=\mu\,n$ by~\eqref{eq:nu-rho}, the trading term~\eqref{eq:F-def} splits over the camps. It reads
$\Free_1[\varrho](p)=\int_A n(a)\,F_1[\varrho](p,a)\dd a$, where
\begin{equation}
  F_1[\varrho](p,a)\;:=\;\iint\bigl[-U\bigr]\varrho\,\mu\dd q\dd v
  \;+\;\theta\!\iint\varrho\log\varrho\;\mu\dd q\dd v
  \label{eq:Gdef}
\end{equation}
is the trading energy of camp $a$. Every other term of~\eqref{eq:Ftype} except the type entropy is already an
integral against $n$, so collecting the integrands gives
\begin{equation}
  \Free_2[\varrho,n](p)\;=\;\int_A E[\varrho,n](p,a)\,n(a)\dd a
  \;+\;\theta\!\int_A n(a)\log n(a)\dd a ,
  \label{eq:F2E}
\end{equation}
where the \emph{type energy} of camp $a$ is
\begin{equation}
  \begin{aligned}
  E[\varrho,n](p,a)\;:=\;&F_1[\varrho](p,a)
  \;+\;\tfrac12 c(a)\bigl(\tv(a)-\Phi(p,a)\bigr)^2
  \;+\;\tfrac12 \iota(a)\bigl(\tv(a)-f(a)\bigr)^2\\[2pt]
  &+\;\tfrac12 h\bigl(\tv(a)-\bar v[n]\bigr)^2
  \;-\;\theta S_\mu(a)
  \;+\;\tfrac12\bigl(c(a)+\iota(a)+h\bigr)\Var_\mu(v\mid a) .
  \end{aligned}
  \label{eq:Erho}
\end{equation}
We write $E(a)$ for $E[\varrho,n](p,a)$, leaving the price, the holding law and the type law implicit.

\begin{lemma}[The field on the type law and its critical points]
\label{prop:fields}
With the type energy \eqref{eq:Erho}, the following hold.
\begin{enumerate}[label=\textup{(\roman*)}, leftmargin=*]
\item \textbf{(First variation.)} The first variation of the free energy~\eqref{eq:F2E} in the type law is
\begin{equation}
  \frac{\delta\Free_2}{\delta n}[\varrho,n](p,a)
  \;=\;E[\varrho,n](p,a)+\theta\bigl(1+\log n(a)\bigr) .
  \label{eq:twovars}
\end{equation}
\item \textbf{(Critical points.)} The critical points of
$\Free_2[\varrho,\cdot\,](p)$ on $\ProbSp(A)$ are the
\emph{logit fixed points}
\begin{equation}
  n(a)\;=\;\frac{e^{-E[\varrho,n](p,a)/\theta}}{\sum_{a'\in A}e^{-E[\varrho,n](p,a')/\theta}} ,
  \qquad a\in A.
  \label{eq:logitfp}
\end{equation}
\end{enumerate}
\end{lemma}

\begin{proof}
\emph{(i)} By \eqref{eq:F2E} and the product
rule,
\[
  \frac{\delta\Free_2}{\delta n}(a)\;=\;E(a)\;+\;\theta\bigl(1+\log n(a)\bigr)
  \;+\;\int_A n(b)\,\frac{\delta E(b)}{\delta n(a)}\dd b .
\]
Only the herd term of $E(b)$ depends on $n$, through the grand-mean valuation
$\bar v[n]$, which is linear in $n$ by \eqref{eq:meanval}, so that
$\delta\bar v[n]/\delta n(a)=\tv(a)$. Hence
$\delta E(b)/\delta n(a)=-h\bigl(\tv(b)-\bar v[n]\bigr)\tv(a)$, and
\begin{equation}
  \int_A n(b)\,\frac{\delta E(b)}{\delta n(a)}\dd b
  \;=\;-\,h\,\tv(a)\!\int_A\bigl(\tv(b)-\bar v[n]\bigr)\,n(b)\dd b\;=\;0 ,
  \label{eq:anchor}
\end{equation}
because $\bar v[n]$ is the mean of $\tv$ under $n$. This gives
\eqref{eq:twovars}.

\emph{(ii)} A type law $n$ is a critical point of
$\Free_2[\varrho,\cdot\,](p)$ on $\ProbSp(A)$ when the derivative of $\Free_2$
vanishes along every direction $\delta n$ that stays in $\ProbSp(A)$,
\[
  \sum_{a\in A}\frac{\delta\Free_2}{\delta n}(a)\,\delta n(a)\;=\;0
  \qquad\text{for every }\delta n\text{ with }\sum_{a\in A}\delta n(a)=0 .
\]
The vectors $\delta n$ with $\sum_a\delta n(a)=0$ are exactly those orthogonal to
the constants, so this holds exactly when the field~\eqref{eq:twovars} takes the
same value in every camp. By (i) this means that $E+\theta\log n$ takes the
same value in every camp, and normalising gives \eqref{eq:logitfp}.
\end{proof}

The type law appears on both sides of \eqref{eq:logitfp}, because the
type energy depends on it through the grand-mean valuation $\bar v[n]$ of the
herd.

\begin{remark}[Analogues of the logit fixed point]
\label{rem:logitanalogues}
The logit fixed point is the
analogue of the discrete-choice equilibrium of \citep{BrockHommes1998} and, through the dependence of $E$ on the grand-mean
valuation $\bar v[n]$, of the discrete choice with social interactions of
\citep{BrockDurlauf2001}, whose mean choice solves a fixed-point equation of
the same kind. That mean choice is a rest point of the mean dynamics that \citep{BlumeDurlauf2003} derive from
the logit revision of \citet{Blume1993}, with a type in the role of a strategy. Its characterisation in Lemma~\ref{prop:fields}, as a critical point of the average type energy plus the type entropy, is the analogue of the derivation of the logit of \citet{MattssonWeibull2002} from a cost of effort, made here for a population.
\end{remark}

\subsection[The rates of migration and their dissipation]{The rates of migration and their dissipation}
\label{sec:twogeom}

In Part~\ref{part:one} a holding
changes continuously, and with many traders the holding law follows the Fokker--Planck equation~\eqref{eq:intro-fp}, which rests at
the Boltzmann law. A type cannot
move continuously, because no type lies between two camps. An agent changes type by a
jump, as it leaves one camp for another at a rate, and with many agents the
counterpart of the Fokker--Planck equation is a system of ordinary
differential equations on $\ProbSp(A)$, which rests at the logit fixed points.

If an agent in camp $a$ moves to camp $a'$ at the rate
$\lambda_{a\to a'}$, then in a short time $dt$ camp $a$ loses the fraction
$\lambda_{a\to a'}\,n(a)\dd t$ of the population to camp $a'$ and gains
$\lambda_{a'\to a}\,n(a')\dd t$ from it. An agent that switches to camp $a'$ draws its valuation from $\mu(\cdot\mid a')$, as in Section~\ref{sec:collapseF2}, and we assume that it also draws its holding from the holding law of camp $a'$, so that migration moves the type law alone. With many agents the law of large
numbers turns this balance into the \emph{migration equation}, the left part of~\eqref{eq:flowtype-a} in the introduction,
the master equation of the jumps, which takes the place of the
Fokker--Planck equation. When the rates are Lipschitz functions of the type law alone, as at a frozen
holding law and a fixed price, this limit is a theorem of
\citet{Kurtz1970}, and otherwise it is formal. The rates decide the migration, and an agent sets
them by comparing the energies of two camps.

By~\eqref{eq:F2E}, an agent who moves from camp $a$ to camp $a'$
changes $\Free_2$, apart from its type entropy, by $E(a')-E(a)$, so
the type energy sets its rate, and the type entropy enters only through the
mass $n(a)$ that the rate multiplies in \eqref{eq:flowtype-a}. At the temperature
$\theta$ the agent picks camp $a'$ over camp $a$ with the logit odds
$\lambda_{a\to a'}/\lambda_{a'\to a}=e^{-[E(a')-E(a)]/\theta}$, the odds of
detailed balance with the logit law of the type energy and the only ones under
which the one-way flows $\lambda_{a\to a'}\,n(a)$ and $\lambda_{a'\to a}\,n(a')$
balance at the logit fixed point~\eqref{eq:logitfp}. A rate with these odds is
a factor symmetric in $a$ and $a'$ times $e^{-[E(a')-E(a)]/2\theta}$, and with a
constant factor these are the logit rates, the right part of~\eqref{eq:flowtype-a}, with base switching rate $\lambda>0$.

We define the \emph{migration dissipation}
\begin{equation}
  \mathcal D_n\;:=\;\sum_{a,a'\in A}\lambda\sqrt{n_t(a)\,n_t(a')}\;
  \Delta(a,a')\,\sinh\frac{\Delta(a,a')}{2\theta} ,
  \label{eq:dissipations}
\end{equation}
where
\begin{equation}
  \Delta(a,a')\;:=\;\frac{\delta\Free_2}{\delta n}(a)\;-\;\frac{\delta\Free_2}{\delta n}(a')
  \;=\;E(a)-E(a')+\theta\log\frac{n_t(a)}{n_t(a')}
  \label{eq:Delta}
\end{equation}
is the difference of the field~\eqref{eq:twovars} between the camps $a$ and
$a'$. The migration dissipation is the rate at which migration lowers the free
energy, and it is non-negative, since $x\sinh(x/2\theta)\ge0$ for every real $x$.

\begin{proposition}[Dissipation of migration]
\label{prop:migration}
Let the type law move by the migration equation~\eqref{eq:flowtype-a}
with its logit rates. Then it stays positive in every camp, and
the following hold at every instant, whatever the holding law and the price.
\begin{enumerate}[label=\textup{(\roman*)}, leftmargin=*]
\item \textbf{(Dissipation.)} The first variation of the free energy, read at the current holding law and
price, satisfies
\begin{equation}
  \sum_{a\in A}\frac{\delta\Free_2}{\delta n}(a)\,\partial_tn_t(a)\;=\;-\,\mathcal D_n .
  \label{eq:migid}
\end{equation}
\item \textbf{(Zero dissipation.)} The migration dissipation vanishes exactly at the critical points of
$\Free_2[\varrho_t,\cdot\,](p_t)$, the logit fixed points~\eqref{eq:logitfp} at
$\varrho_t$ and $p_t$,
\begin{equation}
  \mathcal D_n=0\quad\text{if and only if}\quad\Delta\equiv0 .
  \label{eq:fixedrestII}
\end{equation}
\end{enumerate}
\end{proposition}

\begin{proof}
The type law is positive in every camp. By \eqref{eq:flowtype-a}
an empty camp gains agents at the positive rate
$\sum_{a'}\lambda_{a'\to a}\,n_t(a')$, and agents leave a camp at the rate
$n_t(a)\sum_{a'}\lambda_{a\to a'}$, proportional to its mass, so a positive
$n_t(a)$ stays positive.

\emph{(i)} Since
$n_t(a)=\sqrt{n_t(a)\,n_t(a')}\,e^{\frac12\log(n_t(a)/n_t(a'))}$, the
rates in~\eqref{eq:flowtype-a} and \eqref{eq:Delta} give
\[
  \lambda_{a\to a'}\,n_t(a)\;=\;\lambda\sqrt{n_t(a)\,n_t(a')}\;e^{\Delta(a,a')/2\theta} .
\]
Subtracting the same expression with $a$ and $a'$ exchanged, the net flow
of agents from $a$ to $a'$ is
\begin{equation}
  j(a,a')\;:=\;\lambda_{a\to a'}\,n_t(a)-\lambda_{a'\to a}\,n_t(a')
  \;=\;2\lambda\sqrt{n_t(a)\,n_t(a')}\,\sinh\frac{\Delta(a,a')}{2\theta} ,
  \label{eq:netflow}
\end{equation}
and \eqref{eq:flowtype-a} reads $\partial_tn_t(a)=-\sum_{a'}j(a,a')$.
Since $\sinh$ has the sign
of its argument,
$j(a,a')$ has the sign of $\Delta(a,a')$, and agents flow from the camp where
the field is higher to the camp where it is lower. Since $j(a',a)=-j(a,a')$,
exchanging $a$ and $a'$ in the double sum gives
\[
  \sum_{a\in A}\frac{\delta\Free_2}{\delta n}(a)\,\partial_tn_t(a)
  \;=\;-\sum_{a,a'\in A}\frac{\delta\Free_2}{\delta n}(a)\,j(a,a')
  \;=\;-\tfrac12\sum_{a,a'\in A}\Delta(a,a')\,j(a,a')
  \;=\;-\,\mathcal D_n ,
\]
where the last equality follows from \eqref{eq:netflow} and \eqref{eq:dissipations}, which is \eqref{eq:migid}.

\emph{(ii)} Every term of \eqref{eq:dissipations} vanishes only where $\Delta(a,a')=0$,
because $n_t$ is positive, so $\mathcal D_n=0$ exactly when $\Delta\equiv0$. A zero $\Delta$
means that the field is the same in every camp, which by
Lemma~\ref{prop:fields}~(ii) holds exactly at the logit fixed
points~\eqref{eq:logitfp}.
\end{proof}

\begin{remark}[Analogues of the switching rates]
\label{rem:rateanalogues}
The logit rates in~\eqref{eq:flowtype-a} are the established switching rule of
heterogeneous-agent models. Switching between two camps appears in the
recruitment model of \citet{Kirman1993}, where an agent moves to the other of
two identical options when an agent of that option recruits it, or by
chance. In
the herding model of \citep{Lux1995} agents switch between two camps at rates
of the form of~\eqref{eq:flowtype-a}. In the strategy revision of \citep{Blume1993}, as
\citep{BlumeDurlauf2003} write it, agents revise their choice at random times
by the logit rule, with rates in detailed balance with a Gibbs law and a
symmetric factor that is not constant.
Proposition~\ref{prop:migration}
holds for the rates of \citep{Blume1993} as well, since its proof uses of
$\lambda$ only that it is positive and the same for a jump and its return, once the symmetric factor takes the place of $\lambda$ inside the dissipation.
In the logit dynamics of potential games the potential, perturbed by an
entropy term, is a Lyapunov function \citep{HofbauerSandholm2007}, the analogue
of Proposition~\ref{prop:migration} with minus the type energy in the role of the payoff.
\end{remark}

\begin{remark}[Migration as a steepest descent]
\label{rem:steepestII}
At a frozen holding law $\varrho$ and a fixed price $p$ the chain rule and Proposition~\ref{prop:migration}~(i)
give $\frac{d}{dt}\Free_2[\varrho,n_t](p)=-\mathcal D_n\le0$, so the free energy decreases. At this frozen
holding law and this fixed price, the migration~\eqref{eq:flowtype-a} is moreover a steepest descent of $\Free_2[\varrho,\cdot\,](p)$, in the
discrete transport geometry of \citep{ErbarFathiLaschosSchlichting2016}. Their result applies because the
logit rates are in detailed balance with the logit law of the type
energy, and the type energy is the first variation of the average type energy, which makes the
rates Gibbs in their sense, and because it allows the type
energy to depend on the type law, as the herd makes it do.
\end{remark}

\subsection[Balance of the zero-cost free energy under clearing]{Balance of the zero-cost free energy under clearing}
\label{sec:movingprice}

Sections~\ref{sec:typefield} and~\ref{sec:twogeom} took the price path as given. Clearing sets it at every instant, and the full dynamics of the endogenous-valuation market then consists of three rules:
\begin{itemize}[leftmargin=*]
\item \emph{Trading} moves the holding law. By Corollary~\ref{prop:F2toF1}, the free energy $\Free_2$ varies in the holding law $\varrho$ as $\Free_1$ does. The field on the holding law is therefore the first variation \eqref{eq:F1var} of Section~\ref{sec:flow}, and, as there, the holding law moves against its derivative, by the trading equation~\eqref{eq:intro-fp} of Part~\ref{part:one} on every fibre, with $\nu=\mu\,n_t$.
\item \emph{Migration} moves the type law by the migration equation~\eqref{eq:flowtype-a}, with logit rates set by the type energy~\eqref{eq:Erho} of Section~\ref{sec:typefield}.
\item \emph{Clearing} is the clearing condition~\eqref{eq:intro-clearing} on the population $\rho_t=\varrho_t\,\mu\,n_t$. Unlike in Part~\ref{part:one}, it fixes the price only implicitly. Trading moves the mean holding at the rate $\int w\,\rho_t\dd q\dd v\dd a-p_t$ of~\eqref{eq:meanrate}, and migration moves it too, since the camps hold different mean holdings $\E_\rho[q\mid a]$, so under clearing the price solves
\begin{equation}
  p_t\;=\;\int w\,\rho_t\dd q\dd v\dd a\;+\;\int_A\partial_tn_t(a)\,\E_{\rho_t}[q\mid a]\dd a ,
  \label{eq:pricemeanII}
\end{equation}
an equation, since the logit rates in~\eqref{eq:flowtype-a} depend on the price. Under the trading
equation~\eqref{eq:intro-fp} and the migration equation~\eqref{eq:flowtype-a}, the clearing
condition~\eqref{eq:intro-clearing} is therefore equivalent to~\eqref{eq:pricemeanII} for a population that starts
cleared. Theorem~\ref{prop:pricedescent} takes a solution as given.
\end{itemize}

The
price enters $\Free_2$ in two places. It is \emph{paid} in the trading term,
linearly against the mean holding $\E_{\rho}[q]$, which clearing holds
fixed, and it is \emph{chased} in the chartist target $\Phi(p,a)$. The
zero-cost free energy
\begin{equation}
  \Free_2^{\circ}[\varrho,n](p)\;:=\;\Free_2[\varrho,n](p)\;-\;p\,\E_{\rho}[q] ,
  \label{eq:F20-def}
\end{equation}
the analogue of $\Free_1^{\circ}$ of \eqref{eq:F0-def}, removes the first
appearance and keeps the second. As in Part~\ref{part:one}, the clearing price is the multiplier of the
clearing constraint.

\begin{theorem}[Energy balance and rest under clearing]
\label{prop:pricedescent}
Let $(\varrho_t,n_t,p_t)$ solve the trading equation~\eqref{eq:intro-fp},
the migration equation~\eqref{eq:flowtype-a} and the clearing
condition~\eqref{eq:intro-clearing}. Assume that
$t\mapsto(\varrho_t,n_t,p_t)$ and each chartist target $\Phi(\cdot,a)$ are differentiable and that $n_t(a)>0$ on $A$,
with decay at large holdings \textup{(H1)} and a regular partition function
\textup{(H2)}. Then the following
hold.
\begin{enumerate}[label=\textup{(\roman*)}, leftmargin=*]
\item \textbf{(Energy balance.)} The zero-cost free energy changes at the rate
\begin{equation}
  \frac{d}{dt}\,\Free_2^{\circ}[\varrho_t,n_t](p_t)
  \;=\;-\,\mathcal D_\varrho\;-\;\mathcal D_n\;+\;\dot p_t\,\partial_p\Free_2^{\circ},
  \label{eq:pricedescent}
\end{equation}
with the trading dissipation $\mathcal D_\varrho$ of \eqref{eq:Drho} and the
migration dissipation $\mathcal D_n$ of \eqref{eq:dissipations}.
\item \textbf{(Descent.)} Without chasing of the price, that is, when
\begin{equation}
  c(a)\,\partial_p\Phi(p,a)\;\equiv\;0 ,
  \label{eq:nochasing}
\end{equation}
the zero-cost free energy decreases
along the dynamics, $\tfrac{d}{dt}\Free_2^{\circ}=-\mathcal D_\varrho-\mathcal
D_n\le0$, and the dynamics has no non-constant periodic orbit.
\item \textbf{(Rest points.)} With or without chasing of the price, the rest points are the critical points of
$\Free_2$ at a clearing price $p$ of~\eqref{eq:pricemean}. In them the holding law is the Boltzmann law $\widehat\varrho_p$ of
Definition~\ref{def:equil-objects} on every fibre, the type law is a logit fixed point~\eqref{eq:logitfp}, and both
dissipations vanish,
\begin{equation}
  \mathcal D_\varrho=\mathcal D_n=0 .
  \label{eq:clearrestII}
\end{equation}
\end{enumerate}
\end{theorem}

\begin{proof}
On every fibre the holding law follows the trading equation~\eqref{eq:intro-fp} with $\nu=\mu\,n_t$, so Proposition~\ref{prop:trading} applies. The positivity of the type law makes
$\log n_t$, and so the field \eqref{eq:twovars}, finite.

\emph{(i)} As in the proof of Theorem~\ref{prop:cleardescent}~(i), by the chain rule,
\[
  \begin{aligned}
  \frac{d}{dt}\,\Free_2^{\circ}[\varrho_t,n_t](p_t)
  &=\int\frac{\delta\Free_2^{\circ}}{\delta\varrho}\,\partial_t\varrho_t\,\nu
  +\sum_{a\in A}\frac{\delta\Free_2^{\circ}}{\delta n}(a)\,\partial_tn_t(a)
  +\dot p_t\,\partial_p\Free_2^{\circ}\\
  &=\int\frac{\delta\Free_2}{\delta\varrho}\,\partial_t\varrho_t\,\nu
  +\sum_{a\in A}\frac{\delta\Free_2}{\delta n}(a)\,\partial_tn_t(a)
  -p_t\,\frac{d}{dt}\E_{\rho_t}[q]
  +\dot p_t\,\partial_p\Free_2^{\circ} ,
  \end{aligned}
\]
where the second equality holds because $p\,\E_{\rho}[q]=p\sum_an(a)\iint q\,\varrho\,\mu\dd q\dd v$, so
by~\eqref{eq:F20-def} $\delta\Free_2^{\circ}/\delta\varrho=\delta\Free_2/\delta\varrho-p_tq$ and
$\delta\Free_2^{\circ}/\delta n(a)=\delta\Free_2/\delta n(a)-p_t\E_{\rho}[q\mid a]$, with the variations of
$\Free_2$ read at $p_t$. Unlike in Theorem~\ref{prop:cleardescent}, the last
term need not vanish.
The third term vanishes because clearing holds $\E_{\rho_t}[q]$ at $\bar s$.
By \eqref{eq:tradeid} the first term is $-\mathcal D_\varrho$, and by
\eqref{eq:migid} the second term is $-\mathcal D_n$. Together these give \eqref{eq:pricedescent}.

\emph{(ii)} The trading term depends on the price only through the cost
$p\,\E_{\rho}[q]$, which $\Free_2^{\circ}$ removes, so the derivative of
$\Free_2^{\circ}$ in the price comes from the chartist term alone,
\begin{equation}
  \partial_p\Free_2^{\circ}
  \;=\;-\int_A c(a)\bigl(\tv(a)-\Phi(p_t,a)\bigr)\,\partial_p\Phi(p_t,a)\,n_t(a)\dd a .
  \label{eq:dpF2}
\end{equation}
Under \eqref{eq:nochasing} this derivative vanishes, so
\eqref{eq:pricedescent} gives
$\tfrac{d}{dt}\Free_2^{\circ}=-\mathcal D_\varrho-\mathcal D_n$, which is
non-positive because both dissipations are non-negative. By Propositions~\ref{prop:trading}~(ii)
and~\ref{prop:migration}~(ii) the energy decreases strictly away from the rest points of (iii), so the dynamics has
no non-constant periodic orbit.

\emph{(iii)} At a rest point the price does not move, so chasing plays no role, and $\partial_t\varrho_t=0$ and
$\partial_tn_t=0$ at a clearing price $p$. By~\eqref{eq:tradeid} and~\eqref{eq:migid} both dissipations then vanish,
so by Propositions~\ref{prop:trading}~(ii) and~\ref{prop:migration}~(ii) the holding law is the Boltzmann law
$\widehat\varrho_p$ and the type law a logit fixed point. Conversely, at such a state the flux
of~\eqref{eq:intro-gradient} and the net flows~\eqref{eq:netflow} vanish, so neither law moves, and the price stays at
$p$ as in the proof of Theorem~\ref{prop:cleardescent}~(ii). Since
$\Free_2$ varies in $\varrho$ as $\Free_1$ does, by~\eqref{eq:F1var} its first variation in $\varrho$ is constant on
every fibre exactly at $\widehat\varrho_p$, and by Lemma~\ref{prop:fields}~(ii) its first variation in $n$ is
constant on $A$ exactly at a logit fixed point, so these states are the critical points of $\Free_2$ at the price
$p$.
\end{proof}

When~\eqref{eq:nochasing} fails, the power $\dot p_t\,\partial_p\Free_2^{\circ}$ that the moving target feeds
into the population has no fixed sign, so the energy no longer rules out cycles, as in a market that the chartist pull
destabilises.

\begin{remark}[Steepest descent under clearing]
\label{rem:steepestclear}
Unlike Remarks~\ref{rem:steepest} and~\ref{rem:steepestII}, which hold at a fixed price, under
clearing the price couples all fibres and camps, as in Remark~\ref{rem:steepestclearI}. In addition,
trading and migration require a joint geometry, and whether together they are one steepest descent in it
is open, even at a fixed price and without chasing of the price.
\end{remark}

\begin{remark}[Soft clearing]
\label{rem:softclearing}
The clearing constraint can be replaced by the penalty
$\tfrac{1}{2\chi}(\E_{\rho}[q]-\bar s)^2$ added to $\Free_2^{\circ}$, for a
constant $\chi>0$. The price is then
$p=(\E_{\rho}[q]-\bar s)/\chi$, which responds linearly to excess demand,
with price impact
$1/\chi$, and hard clearing is the
formal limit $\chi\to0$. A market maker absorbs the gap between supply and
demand, selling
$\E_{\rho}[q]-\bar s=\chi p$ units at the price $p$, and a larger $\chi$
makes the market deeper. The price is an explicit function of the population,
so trading and migration are closed equations. The first variation of the penalty is $p\,\delta\E_{\rho}[q]$ at
this price, the variation of the cost $p\,\E_{\rho}[q]$ that $\Free_2^{\circ}$ removes, so the penalised energy has
the first variations of $\Free_2$ at the price $p$. Under \eqref{eq:nochasing} it therefore
decreases along the price-taking dynamics, by~\eqref{eq:tradeid} and~\eqref{eq:migid}, and this dynamics is formally its steepest
descent.
\end{remark}

\section[The adiabatic limit]{The adiabatic limit}
\label{sec:typeF}

In the dynamics of Section~\ref{sec:geometry} an agent decides whether to
change camp by comparing the energies of the camps. These energies depend on
the current holding law of every camp, so the migration is not a closed
equation for the type law, and the motion of the full dynamics, with its
trading equation on every fibre, is hard to determine. Holdings,
however, move much faster than types. In modern electronic markets positions
are rebalanced within seconds, while a trading style changes over weeks or
months, so an agent rebalances many times between two changes of camp, for instance from optimist to
pessimist.

From here on, for the sake of simplicity, the utility is CARA--Gaussian, $B\equiv0$ in~\eqref{eq:u-decomp},
\[
  U(q,p,v,a)\;=\;q(v-p)-\frac{q^2}{2\kappa(a)} ,
\]
which makes the computations explicit, the clearing price included. The partition function is then regular
\textup{(H2)}, since the valuation laws have finite variance, and an attainable supply \textup{(H3)} at every type law
reads $\bar s<\min_a\kappa(a)\tv(a)$.

At a frozen type law the drift $w-p_t=v-p_t-q/\kappa(a)$ has slope $-1/\kappa(a)$ in the holding, so the holding
law of every fibre relaxes to the Boltzmann law at the current price at the rate $1/\kappa(a)$,
while agents switch camps at rates proportional to $\lambda$, by
\eqref{eq:flowtype-a}. This section therefore works in the \emph{adiabatic limit}, in which $\lambda$ is small
against the slowest of these rates, $\min_a1/\kappa(a)$, positive since $A$ is finite. In this limit the holding law is at every instant the
Boltzmann law for the current type law and price.

The type law is not frozen in this limit. It keeps moving on the slow
timescale of the types, and the price and the holding law follow it. Once the
holding law has settled, the energies that an agent compares depend on the type
law and the price alone, so the migration becomes a closed equation for the
type law. Section~\ref{sec:typeenergy} computes what is left of the free energy once the
holding law settles, an energy on the camps
alone, which depends on the rest of the market only through the price and the
crowd's average valuation. Section~\ref{sec:typerules} lets agents switch camps
on this energy by a logit rule.

\subsection[The energy left once the holding law settles]{The energy left once the holding law settles}
\label{sec:typeenergy}

Once the holding law settles, the type energy~\eqref{eq:Erho} of a camp is the
sum of two fields. The valuation field gathers the trading surplus and the three pulls on the type-mean
valuation, each a squared distance of $\tv(a)$ from an anchor. The dispersion field collects what the spread
of valuations and holdings within the camp contributes to its energy.

\begin{definition}[Reduced type energy]
\label{def:reduced}
The \emph{reduced type energy} of camp $a$ is defined as
\begin{equation}
  \widehat{E}[n](p,a)\;:=\;\eta[n](p,a)\;+\;\zeta(a) ,
  \label{eq:typeenergy}
\end{equation}
where the \emph{valuation field} $\eta$ is
\begin{equation}
  \eta:=\underbrace{-\tfrac12\kappa(a)\bigl(\tv(a)-p\bigr)^2}_{\text{trading surplus}}
  +\underbrace{\tfrac12 c(a)\bigl(\tv(a)-\Phi(p,a)\bigr)^2}_{\text{chartist pull}}
  +\underbrace{\tfrac12 \iota(a)\bigl(\tv(a)-f(a)\bigr)^2}_{\text{fundamental pull}}
  +\underbrace{\tfrac12 h\bigl(\tv(a)-\bar v[n]\bigr)^2}_{\text{herd pull}} ,
  \label{eq:pricefield}
\end{equation}
and the \emph{dispersion field} $\zeta$ is
\begin{equation}
  \zeta\;:=\;-\,\theta\,S_\mu(a)
  \;+\;\tfrac12\bigl(c(a)+\iota(a)+h-\kappa(a)\bigr)\Var_\mu(v\mid a)
  \;-\;\tfrac\theta2\log\bigl(2\pi\theta\,\kappa(a)\bigr).
  \label{eq:dispfield}
\end{equation}

\end{definition}

The trading surplus is the utility that an agent valuing the asset at $\tv(a)$ draws from its mean--variance
holding $\kappa(a)(\tv(a)-p)$. It enters with a minus sign, so the reduced type energy rewards disagreement with the price.

\begin{lemma}[Reduction over the holding law]
\label{lem:holdred}
At every type law $n$ and price $p$, $\Free_2[\,\cdot\,,n](p)$ is minimised over
the holding law fibre by fibre, at the Boltzmann law $\widehat\varrho_p$. Let
$\Fred[n](p):=\min_\varrho\Free_2[\varrho,n](p)$ be the \emph{reduced free energy}. Then the following hold.
\begin{enumerate}[label=\textup{(\roman*)}, leftmargin=*]
\item \textbf{(Reduced type energy.)} At any holding law $\varrho$, the type energy differs from the reduced
type energy by the adiabatic gap
\begin{equation}
  E[\varrho,n](p,a)-\widehat{E}[n](p,a)\;=\;F_1[\varrho](p,a)-\min_{\varrho'}F_1[\varrho'](p,a)\;\ge\;0 ,
  \label{eq:adiabatic-gap}
\end{equation}
with equality exactly at the Boltzmann holding law, so $\widehat{E}[n](p,a)=\min_\varrho E[\varrho,n](p,a)$.
\item \textbf{(Reduced free energy.)} The reduced free energy is
\begin{equation}
  \Fred[n](p)\;=\;\int_A\widehat{E}[n](p,a)\,n(a)\dd a\;+\;\theta\!\int_A n(a)\log n(a)\dd a ,
  \label{eq:Fredvar}
\end{equation}
and its first variation is
$\delta\Fred/\delta n(a)=\widehat{E}[n](p,a)+\theta\bigl(1+\log n(a)\bigr)$.
\end{enumerate}
\end{lemma}

\begin{proof}
On every fibre $(v,a)$, Definition~\ref{def:equil-objects} gives
$-U=-\theta\log\widehat\varrho_p-\theta\log Z(p,v,a)$, as in~\eqref{eq:KL}, so with the closed
form~\eqref{eq:Zcara} of $Z$
\[
  \int(-U)\,\varrho\dd q+\theta\!\int\varrho\log\varrho\dd q
  \;=\;\theta\,\mathrm{KL}\bigl(\varrho\,\|\,\widehat\varrho_p\bigr)-\tfrac12\kappa(a)(v-p)^2
  -\tfrac\theta2\log\bigl(2\pi\theta\kappa(a)\bigr) ,
\]
so the left side is minimised exactly at the Boltzmann law. By~\eqref{eq:Gdef} the trading energy
$F_1[\varrho](p,a)$ of camp $a$ is the average of the left side against $\mu(\cdot\mid a)$, and the holding law enters
$\Free_2$ only through its trading term $\Free_1[\varrho](p)=\int_A n(a)\,F_1[\varrho](p,a)\dd a$. Hence $\Free_2[\,\cdot\,,n](p)$ and every $F_1[\,\cdot\,](p,a)$ are minimised fibre by fibre at
$\widehat\varrho_p$, and averaging the minimum against $\mu(\cdot\mid a)$ with \eqref{eq:var-split} at $x=p$ gives
\begin{equation}
  \widehat{F}_1(p,a)\;:=\;\min_\varrho F_1[\varrho](p,a)
  \;=\;-\tfrac12\kappa(a)\bigl(\tv(a)-p\bigr)^2
  \;-\;\tfrac12\kappa(a)\Var_\mu(v\mid a)
  \;-\;\tfrac\theta2\log\bigl(2\pi\theta\kappa(a)\bigr).
  \label{eq:F1hat}
\end{equation}

\emph{(i)} By~\eqref{eq:Erho} the type energy depends on the holding law only through $F_1[\varrho](p,a)$.
Putting $\widehat F_1(p,a)$ in its place gives $\eta+\zeta=\widehat E$ of Definition~\ref{def:reduced}, since the
squared distance in $\widehat F_1$ is the trading surplus of $\eta$, and its variance and thermal parts join the term
of the frozen valuation law in $\zeta$. Hence $E-\widehat E=F_1[\varrho](p,a)-\widehat F_1(p,a)$, which is
non-negative and vanishes exactly at the Boltzmann law.

\emph{(ii)} By~\eqref{eq:F2E}, $\Free_2$ is the average of the type energies plus the type
entropy, which does not depend on the holding law. At $\widehat\varrho_p$ every camp attains its minimum $\widehat E$
by (i), so the minimum $\Fred$ of $\Free_2$ is~\eqref{eq:Fredvar}. It has the
form~\eqref{eq:F2E} with $\widehat E$ in place of $E$, and only the herd term of $\widehat E$ depends on $n$, through
$\bar v[n]$, as in $E$. The proof of Lemma~\ref{prop:fields}~(i) therefore gives its first variation.
\end{proof}

Once the holding law has settled, an agent thus rates a camp by the trading surplus that the camp's own
valuation promises.

\subsection[The dynamics as a logit switching rule]{The dynamics as a logit switching rule}
\label{sec:typerules}

In the adiabatic limit the dynamics of Section~\ref{sec:movingprice} reduces to a migration of the type
law. At each instant the type law fixes, in this order, the price, the holding law and the rates of migration.
The price is the clearing price~\eqref{eq:intro-price}, the solution $p_*(n)$ of~\eqref{eq:clearfinite}, which
depends on the type law alone, and $p_t=p_*(n_t)$. The holding law of every fibre is the Boltzmann law $\widehat\varrho_{p_t}$ at this price, where
the trading dissipation vanishes by Proposition~\ref{prop:trading}~(ii), and there the type energy $E$
of~\eqref{eq:Erho} equals the reduced type energy $\widehat{E}$ by Lemma~\ref{lem:holdred}~(i). Migration then
follows~\eqref{eq:flowtype-a} with
\[
  \widehat{E}(a)\;:=\;\widehat{E}[n_t]\bigl(p_*(n_t),a\bigr)
\]
in place of $E(a)$. This
is the \emph{reduced migration equation}
\begin{equation}
  \partial_t n_t(a)\;=\;\sum_{a'\in A}\bigl[\widehat\lambda_{a'\to a}\,n_t(a')
  -\widehat\lambda_{a\to a'}\,n_t(a)\bigr] ,
  \qquad
  \widehat\lambda_{a\to a'}\;=\;\lambda\,e^{-[\widehat{E}(a')-\widehat{E}(a)]/2\theta} ,
  \label{eq:reducedmig}
\end{equation}
a closed equation on $\ProbSp(A)$, because the price $p_t=p_*(n_t)$ and the holding law $\widehat\varrho_{p_t}$
follow the type law.

Read at this holding law and this price, the zero-cost free energy~\eqref{eq:F20-def} becomes a
function of the type law alone. There $\Free_2$ takes its minimum $\Fred$ by Lemma~\ref{lem:holdred}~(ii), and the
mean holding is $\bar s$ by~\eqref{eq:clearfinite}, so this function is the \emph{reduced zero-cost free energy}
\begin{equation}
  \Fred^{\circ}[n]\;:=\;\Fred[n]\bigl(p_*(n)\bigr)\;-\;p_*(n)\,\bar s .
  \label{eq:Fred0}
\end{equation}
 This energy plays for the reduced migration equation the role that $\Free_2^{\circ}$ plays for the full dynamics in
Theorem~\ref{prop:pricedescent}.

\begin{theorem}[Descent and rest of the reduced migration equation]
\label{prop:reduceddescent}
Let the type law $n_t$ solve the reduced
migration equation~\eqref{eq:reducedmig} at the clearing price~\eqref{eq:intro-price}, $p_t=p_*(n_t)$, with $t\mapsto n_t$ and each chartist
target $\Phi(\cdot,a)$ differentiable and $n_t(a)>0$ on $A$. Then the following hold.
\begin{enumerate}[label=\textup{(\roman*)}, leftmargin=*]
\item \textbf{(Energy balance.)} The reduced zero-cost free energy~\eqref{eq:Fred0} changes at the rate
\begin{equation}
  \frac{d}{dt}\,\Fred^{\circ}[n_t]\;=\;-\,\widehat{\mathcal D}_n\;+\;\dot p_t\,\partial_p\Free_2^{\circ} ,
  \label{eq:reducedbalance}
\end{equation}
where $\widehat{\mathcal D}_n$ is the migration dissipation~\eqref{eq:dissipations} with $\delta\Fred/\delta n$
of Lemma~\ref{lem:holdred}~(ii) in place of $\delta\Free_2/\delta n$, and $\partial_p\Free_2^{\circ}$ is~\eqref{eq:dpF2}, both read
at $n_t$ and the clearing price $p_t$.
\item \textbf{(Descent.)} Without chasing of the price,
\eqref{eq:nochasing}, the reduced zero-cost free energy decreases,
\begin{equation}
  \frac{d}{dt}\Fred^{\circ}[n_t]\;=\;-\,\widehat{\mathcal D}_n\;\le\;0 .
  \label{eq:reduceddescent}
\end{equation}
\item \textbf{(Rest points.)} The type law is at rest if and only if it is
a logit fixed point \eqref{eq:intro-logit} at its clearing price $p_*(n_t)$ of~\eqref{eq:intro-price}, where the dissipation vanishes,
\begin{equation}
  \partial_tn_t=0\quad\text{if and only if}\quad\widehat{\mathcal D}_n=0 .
  \label{eq:reducedrest}
\end{equation}
Without chasing of the price, these are the critical points of $\Fred^{\circ}$.
\end{enumerate}
\end{theorem}

\begin{proof}
\emph{(i)} By~\eqref{eq:clearfinite}, which is affine in the price with slope $-\int_A\kappa\,n\dd a<0$, the
clearing price $p_*(n)$ is a smooth function of $n$, so $p_t$ is differentiable, and the chain rule
applied to~\eqref{eq:Fred0} gives
\begin{equation}
  \frac{d}{dt}\,\Fred^{\circ}[n_t]
  \;=\;\sum_{a\in A}\frac{\delta\Fred}{\delta n}(a)\,\partial_tn_t(a)
  \;+\;\dot p_t\bigl(\partial_p\Fred[n_t](p_t)-\bar s\bigr).
  \label{eq:reducedchain}
\end{equation}
The reduced migration equation~\eqref{eq:reducedmig} and the first variation in Lemma~\ref{lem:holdred}~(ii)
have the forms of~\eqref{eq:flowtype-a} and~\eqref{eq:twovars} with $\widehat E$ in place of $E$, so by the proof of~\eqref{eq:migid} the first term is
$-\widehat{\mathcal D}_n$. The price enters $\Fred$ only through the trading surplus and the chartist term of $\eta$.
The derivative of the first is the aggregate demand, which equals $\bar s$ at the clearing price by the clearing
condition~\eqref{eq:intro-clearing}, and the derivative of the second is $\partial_p\Free_2^{\circ}$ of~\eqref{eq:dpF2}.
The last term of~\eqref{eq:reducedchain} is therefore $\dot p_t\,\partial_p\Free_2^{\circ}$, which
gives~\eqref{eq:reducedbalance}.

\emph{(ii)} Under~\eqref{eq:nochasing}, $\partial_p\Free_2^{\circ}=0$ by~\eqref{eq:dpF2}, so~\eqref{eq:reducedbalance}
gives~\eqref{eq:reduceddescent}, since $\widehat{\mathcal D}_n$, like $\mathcal D_n$, is non-negative.

\emph{(iii)} At a rest point the type law and the price $p_t=p_*(n_t)$ do not move, so $\Fred^{\circ}[n_t]$ is
constant and $\dot p_t=0$, and~\eqref{eq:reducedbalance} gives $\widehat{\mathcal D}_n=0$. As in the proof of Proposition~\ref{prop:migration}~(ii), $\widehat{\mathcal D}_n$
vanishes exactly when $\delta\Fred/\delta n$ of Lemma~\ref{lem:holdred}~(ii) is constant on $A$, that is, at a logit fixed
point~\eqref{eq:intro-logit} at the clearing price, and there the net flows of~\eqref{eq:reducedmig} vanish, so the
type law does not move. Without chasing of the price, the last term of~\eqref{eq:reducedchain},
$\dot p_t\,\partial_p\Free_2^{\circ}$, vanishes by~\eqref{eq:dpF2}, so the first variation of $\Fred^{\circ}$
is that of Lemma~\ref{lem:holdred}~(ii) at the clearing price, and these logit fixed points are its critical points.
\end{proof}

\begin{remark}[Analogues of the reduced migration equation]
\label{rem:reducedanalogues}
The reduced migration equation~\eqref{eq:reducedmig} is the analogue in continuous time of the switching
of \citep{BrockHommes1997,BrockHommes1998}, who set the fractions of the types at the logit law of their past
fitness once per period, with the intensity of choice in the role of $1/\theta$ and minus the reduced type energy in
the role of the fitness. Rating a camp by the trading surplus that its own valuation promises is the analogue of the
optimal expectations of \citet{BrunnermeierParker2005}, where beliefs balance the utility they let the agent
anticipate against the cost of the worse decisions they cause, and here the fundamental pull plays a part like that
cost. The surplus itself comes from the choice of a holding. At the Boltzmann law the trading energy of a camp is minus
the temperature times the inclusive value of that choice, so the choice of a camp is the upper level of a two-level logit
whose lower level is the choice of a holding, as in \citet{McFadden1978}.
\end{remark}

\begin{remark}[Steepest descent of the reduced migration equation]
\label{rem:reducedsteepest}
Unlike the dynamics of Remarks~\ref{rem:steepestclearI} and~\ref{rem:steepestclear},
the reduced migration equation carries no constraint, because at every type law the
market clears at the price $p_*(n)$ of~\eqref{eq:intro-price}. Without chasing of the price, the motion of the price adds nothing to
the variation of $\Fred^{\circ}$, by~\eqref{eq:reducedchain}, so the rates
of the reduced migration equation, which are built on that variation, are Gibbs for
$\Fred^{\circ}$ in the sense of \citep{ErbarFathiLaschosSchlichting2016}. As in
Remark~\ref{rem:steepestII}, the reduced migration equation is then the steepest descent
of $\Fred^{\circ}$ in the discrete transport built from them.
\end{remark}

\section[Existence and multiplicity of equilibria under clearing]{Existence and multiplicity of equilibria under clearing}
\label{sec:typeequil}

Theorems~\ref{prop:pricedescent}~(iii) and~\ref{prop:reduceddescent}~(iii) found where the full and the reduced
dynamics can rest. Section~\ref{sec:typeequil-existence} shows that they rest at the same states, the equilibria, so
these do not depend on the adiabatic limit, and as in Part~\ref{part:one} neither their existence nor their
uniqueness comes for free. Stability, unlike the equilibria, depends on the dynamics. Here a stable equilibrium is a
stable rest point of the reduced migration equation. Its stability under the full dynamics is open, since it needs a
rigorous averaging theorem for the adiabatic limit.

Section~\ref{sec:typeequil-existence} also proves that an equilibrium exists, and that it is unique for a weak
herd without chasing of the price. Unlike in
Part~\ref{part:one}, it need not be unique in general, and Section~\ref{sec:pitchfork} shows that in two
camps the herd and chartist pulls can split the market into a bull and a bear, both stable.

\subsection[Existence and uniqueness of an equilibrium]{Existence and uniqueness of an equilibrium}
\label{sec:typeequil-existence}

An equilibrium is determined by its type law, which sets the clearing price and, through it, the
Boltzmann law. Existence follows from Brouwer's theorem applied to the logit law~\eqref{eq:intro-logit},
and uniqueness from the convexity of the reduced zero-cost free energy when the type entropy outweighs
the herd.

\begin{theorem}[Equilibrium of the endogenous-valuation market]
\label{thm:equivalence}
Assume decay at large holdings \textup{(H1)}, an
attainable supply \textup{(H3)} at every type law, and a chartist target $\Phi(\cdot,a)$ differentiable on $(0,\infty)$
in every camp. Then the following hold.
\begin{enumerate}[label=\textup{(\roman*)}, leftmargin=*]
\item \textbf{(Rest points.)} In the CARA--Gaussian case the rest points of the full dynamics, the trading and migration
equations~\eqref{eq:intro-fp} and~\eqref{eq:flowtype-a} under the clearing condition~\eqref{eq:intro-clearing}, are
exactly the states
\begin{equation}
  p_*=p_*(n_*) ,\qquad \varrho_*=\widehat\varrho_{p_*} ,\qquad n_*(a)\propto e^{-\widehat E[n_*](p_*,a)/\theta} ,
  \label{eq:equilII}
\end{equation}
given by the clearing price~\eqref{eq:intro-price}, the Boltzmann law~\eqref{eq:intro-boltzmann} and a logit
fixed point~\eqref{eq:intro-logit}. Only the last is an equation, and its solutions $n_*$ are exactly the
rest points of the reduced migration equation~\eqref{eq:reducedmig}. Both dynamics therefore rest at the
same states, the equilibria.
\item \textbf{(Existence.)} For every herd weight $h\ge0$ an equilibrium exists, and its price is positive.
\item \textbf{(Uniqueness.)} Without chasing of the price, \eqref{eq:nochasing}, the equilibrium is unique if
\begin{equation}
  h\;<\;\theta/r^2 ,\qquad r:=\tfrac12\Bigl(\max_a\tv(a)-\min_a\tv(a)\Bigr) .
  \label{eq:weakherd}
\end{equation}
\end{enumerate}
\end{theorem}

\begin{proof}
\emph{(i)} By Theorem~\ref{prop:pricedescent}~(iii), which applies since the partition function is regular
\textup{(H2)} in the CARA--Gaussian case, a state $(\varrho,n,p)$ is a rest point
of the full dynamics exactly when $\varrho=\widehat\varrho_p$ on every fibre, $n$ is a logit
fixed point of the type energy $E[\varrho,n](p,\cdot)$, and $p$ clears. At $\varrho=\widehat\varrho_p$ the gap
\eqref{eq:adiabatic-gap} of Lemma~\ref{lem:holdred}~(i) vanishes, so $E=\widehat{E}$, and with
the Boltzmann holding law the clearing condition~\eqref{eq:intro-clearing} gives the clearing
price~\eqref{eq:intro-price}, $p=p_*(n)$. These are the states~\eqref{eq:equilII}. By
Theorem~\ref{prop:reduceddescent}~(iii), the rest points of the reduced migration equation are the logit fixed
points at the clearing price, that is, the type laws of these states.

\emph{(ii)} Define the map $T$ on $\ProbSp(A)$ by
\begin{equation}
  T(n)(a)\;:=\;\frac{e^{-\widehat{E}[n](p_*(n),a)/\theta}}{\sum_{a'\in A}e^{-\widehat{E}[n](p_*(n),a')/\theta}} ,\qquad n\in\ProbSp(A),
  \label{eq:Tmap}
\end{equation}
the logit law of the reduced type energy at the clearing price of $n$, whose fixed points are the
logit fixed points~\eqref{eq:intro-logit}. For a fixed point $n_*$ and $p_*:=p_*(n_*)$, the state $(\widehat\varrho_{p_*},n_*,p_*)$ is of the form~\eqref{eq:equilII}, so it is an equilibrium by (i). The clearing price~\eqref{eq:intro-price} is continuous on $\ProbSp(A)$, since its denominator $\sum_a\kappa(a)n(a)$ is at least $\min_a\kappa(a)>0$, and positive, since
the supply is attainable \textup{(H3)} at every type law. Every term of $\widehat{E}=\eta+\zeta$ is continuous in $(n,p)$ for $p>0$, since $\Phi(\cdot,a)$ is continuous on $(0,\infty)$ and $\bar v[n]$ is linear in $n$. The map is therefore continuous, and it sends $\ProbSp(A)$, which is compact and convex, into the type laws positive in every camp, so by Brouwer's fixed-point theorem it has a fixed point, positive in every camp.

\emph{(iii)} Assume no chasing of the price. Fix a type law $n$ positive in every camp and a direction
$\delta n\ne0$ with $\sum_a\delta n(a)=0$. We write $\delta^2F[\delta n]$ for the second variation of a function $F$
of the type law at $n$ along $\delta n$, and $\delta p_*$ for the variation of the clearing price. By (i) and
Theorem~\ref{prop:reduceddescent}~(iii), the type laws of the equilibria are the critical points of $\Fred^{\circ}$.

\emph{Four parts.} The energy splits as
\[
  \begin{aligned}
  \Fred^{\circ}[n]&\;=\;G(n)+L(n)+H(n)+\theta\sum_a n(a)\log n(a) ,\\
  G(n)&\;=\;-\tfrac12\sum_a\kappa(a)\bigl(\tv(a)-p_*(n)\bigr)^2n(a)-p_*(n)\,\bar s ,\qquad
  H(n)\;=\;\tfrac h2\Bigl(\sum_a\tv(a)^2n(a)-\bar v[n]^2\Bigr) ,
  \end{aligned}
\]
where $G$ is the trading part of~\eqref{eq:Fred0}, $H$ is the herd term with the square expanded, using
$\sum_an(a)=1$, and $L(n)=\sum_a\ell(a)\,n(a)$ collects the chartist, fundamental and dispersion terms, whose
coefficients $\ell(a)$ depend neither on $p$ nor on $n$.

\emph{The trading part.} As in the proof of Theorem~\ref{prop:reduceddescent}~(iii), the first variation
of $G$ is the trading surplus term of the first variation in Lemma~\ref{lem:holdred}~(ii) at the clearing price, $-\tfrac12\kappa(a)(\tv(a)-p_*)^2$.
Varying it again moves only the price, and varying the clearing condition
$\sum_a\kappa(a)(\tv(a)-p_*)\,n(a)=\bar s$ gives $\sum_a\kappa(a)(\tv(a)-p_*)\,\delta n(a)=\delta p_*\sum_a\kappa(a)n(a)$,
so
\[
  \delta^2G[\delta n]\;=\;\delta p_*\sum_a\kappa(a)\bigl(\tv(a)-p_*\bigr)\,\delta n(a)
  \;=\;\Bigl(\sum_a\kappa(a)\,n(a)\Bigr)(\delta p_*)^2\;\ge\;0 .
\]

\emph{The herd and the entropy.} Since $L$ is linear, $\bar v[n]$ is linear in $n$, and the second
derivative of $x\log x$ is $1/x$,
\[
  \delta^2L[\delta n]=0 ,\qquad
  \delta^2H[\delta n]=-h\Bigl(\sum_a\tv(a)\,\delta n(a)\Bigr)^2 ,\qquad
  \delta^2\Bigl(\theta\sum_a n\log n\Bigr)[\delta n]=\theta\sum_a\frac{\delta n(a)^2}{n(a)} .
\]
Let $v_0$ be the centre of the type-mean valuations, so that $r$ is their radius and $|\tv(a)-v_0|\le r$. Since
$\sum_a\delta n(a)=0$ and $\sum_an(a)=1$, the Cauchy--Schwarz inequality with weights $n(a)$ gives
\[
  \begin{aligned}
  \Bigl(\sum_a\tv(a)\,\delta n(a)\Bigr)^2
  &\;=\;\Bigl(\sum_a\bigl(\tv(a)-v_0\bigr)\,\delta n(a)\Bigr)^2\\
  &\;\le\;\sum_a\bigl(\tv(a)-v_0\bigr)^2n(a)\;\sum_a\frac{\delta n(a)^2}{n(a)}
  \;\le\;r^2\sum_a\frac{\delta n(a)^2}{n(a)} .
  \end{aligned}
\]

\emph{Conclusion.} Adding the second variations of the four parts,
\[
  \delta^2\Fred^{\circ}[\delta n]\;\ge\;\bigl(\theta-hr^2\bigr)\sum_a\frac{\delta n(a)^2}{n(a)}\;>\;0
\]
under~\eqref{eq:weakherd}. So $\Fred^{\circ}$ is strictly convex on the type laws positive in every camp, a
convex set, and has at most one critical point there. The type law of an equilibrium is therefore unique,
and by (i) it fixes the clearing price~\eqref{eq:intro-price} and the Boltzmann law~\eqref{eq:intro-boltzmann}, so
the equilibrium is unique.
\end{proof}

For the general kernel of Remark~\ref{rem:generalkernel} the herd term is
$h\sum_{a'}\widehat{\mathcal K}(a,a')\,n(a')$, linear in $n$, so the logit law~\eqref{eq:Tmap} stays continuous and
existence follows by the proof of (ii).

\subsection[Two camps and the bifurcation into bull and bear]{Two camps and the bifurcation into bull and bear}
\label{sec:pitchfork}

Let $A=\{-,+\}$ be
two camps, identical in every primitive except the type-mean valuation. They
share $c,\iota,\kappa,h,\theta$, the target $\Phi(p,a)=p$, and the
fundamental $f(a)=f$, the market has net supply $\bar s$, and the valuation
laws are translates of one another, $\mu(v\mid\pm)=\mu_0(v\mp r)$ for a
law $\mu_0$ with mean $v_0$, so that the type-mean valuations
\eqref{eq:typemean} have centre $v_0$ and radius $r$,
\begin{equation}
  \tv(\pm)=v_0\pm r,\qquad r>0 .
  \label{eq:camps2}
\end{equation}
Camp $+$ is the optimist and camp $-$ the pessimist, with type-mean
valuations $r$ above and below $v_0$. We assume an attainable supply \textup{(H3)} at every type law, which here
reads $\bar s<\kappa(v_0-r)$, so that the price stays positive even when every agent is a pessimist,
as the case of identical agents after \textup{(H3)} shows. The order parameter is the
\emph{tilt} $m$, and the clearing
price follows the grand-mean valuation $\bar v$ of \eqref{eq:meanval},
\begin{equation}
  m:=n(+)-n(-)\in[-1,1],\qquad n(\pm)=\tfrac{1\pm m}{2},\qquad \bar v=v_0+r\,m ,
  \label{eq:order2}
\end{equation}
where $m=0$ is the balanced market, $m>0$ an optimist
majority, a bull, and $m<0$ a pessimist majority, a bear. By
\eqref{eq:order2} the type law is determined by the tilt alone, and
Lemma~\ref{lem:tiltreduction} reduces the equilibria to one equation for $m$
and the reduced migration equation to one equation of motion for $m$.

\begin{lemma}[Reduction to the tilt]
\label{lem:tiltreduction}
In the two camps the following hold.
\begin{enumerate}[label=\textup{(\roman*)}, leftmargin=*]
\item The equilibria are the tilts that
solve the logit fixed-point equation
\begin{equation}
  m=\tanh(\beta m+\alpha),\qquad
  \beta:=\tfrac{r^2(h+c-\kappa)}{\theta},\qquad
  \alpha:=\tfrac{\iota\,r}{\theta}\,(f-v_0)
       -\tfrac{(c-\kappa)r}{\theta\kappa}\,\bar s.
  \label{eq:tanh}
\end{equation}
\item Under the reduced migration equation the tilt moves by
\begin{equation}
  \dot m=2\lambda\cosh(\beta m+\alpha)\,\phi(m),\qquad
  \phi(m):=\tanh(\beta m+\alpha)-m,
  \label{eq:field2}
\end{equation}
so its rest points are the zeros of $\phi$, which are the tilts of (i), and a zero $m_*$ is
linearly stable exactly when $\phi'(m_*)=\beta(1-m_*^2)-1<0$.
\end{enumerate}
\end{lemma}

\begin{proof}
With two camps the type law is determined by the tilt, $n(\pm)=(1\pm m)/2$.
Write $\Delta\widehat E(m):=\widehat{E}(-)-\widehat{E}(+)$ for the gap between the reduced type
energies of the two camps at the clearing price.

\emph{The price and three differences.} Both camps have the responsiveness
$\kappa$ and $n(+)+n(-)=1$, so by \eqref{eq:meanval} the clearing price~\eqref{eq:intro-price}
reads $p_*=(\kappa\bar v-\bar s)/\kappa=\bar v-\bar s/\kappa$, and by
\eqref{eq:order2} $p_*=v_0+r m-\bar s/\kappa$. With
$\tv(\pm)=v_0\pm r$ from \eqref{eq:camps2}, the type-mean valuation
differs from the price, the crowd and the fundamental by
\[
  \tv(\pm)-p_*\;=\;\pm r-r m+\bar s/\kappa,\qquad
  \tv(\pm)-\bar v\;=\;\pm r-r m,\qquad
  \tv(\pm)-f\;=\;\pm r-(f-v_0).
\]

\emph{The gap is linear in the tilt.} The valuation laws are translates of
one another, and an entropy and a variance do not change under a translation,
so the dispersion fields agree, $\zeta(+)=\zeta(-)$, and $\Delta\widehat E=\eta(-)-\eta(+)$.
Since $\Phi(p,a)=p$, the trading surplus and the chartist term of
\eqref{eq:pricefield} combine, and
\[
  \eta(\pm)\;=\;\tfrac12(c-\kappa)(\tv(\pm)-p_*)^2+\tfrac12h(\tv(\pm)-\bar v)^2
  +\tfrac12\iota(\tv(\pm)-f)^2 .
\]
The gap $\Delta\widehat E=\eta(-)-\eta(+)$ is therefore a weighted sum of three
differences of squares. Each of the differences $\tv(\pm)-p_*$, $\tv(\pm)-\bar v$ and $\tv(\pm)-f$ has the form
$\pm r+y$, where $y=\bar s/\kappa-rm$, $-rm$ and $v_0-f$, respectively, does not depend on the camp,
and $(-r+y)^2-(r+y)^2=-4ry$. Hence
\[
  \Delta\widehat E\;=\;2r^2(h+c-\kappa)\,m+2\iota r(f-v_0)
  -2(c-\kappa)r\bar s/\kappa\;=\;2\theta(\beta m+\alpha),
\]
with $\beta$ and $\alpha$ of \eqref{eq:tanh}.

\emph{(i)} By Theorem~\ref{thm:equivalence}~(i) an equilibrium is determined by its type law, which
must be a logit fixed point \eqref{eq:intro-logit} at its clearing price. In two camps the logit fixed point reads $n(+)/n(-)=e^{\Delta\widehat E/\theta}$,
that is, $(1+m)/(1-m)=e^{2(\beta m+\alpha)}$, and solving for $m$ gives
\eqref{eq:tanh}.

\emph{(ii)} \emph{The equation of the tilt.} Since $n(+)=(1+m)/2$,
$\dot m=2\dot n(+)$. By the reduced migration equation~\eqref{eq:reducedmig}, an agent
joins camp $+$ at the rate $\lambda e^{\Delta\widehat E/2\theta}$ and camp $-$ at the
rate $\lambda e^{-\Delta\widehat E/2\theta}$, so the rates depend on the reduced type energies
only through $\Delta\widehat E$. In two camps~\eqref{eq:reducedmig} then reads
$\dot n(+)=\lambda e^{\Delta\widehat E/2\theta}n(-)-\lambda e^{-\Delta\widehat E/2\theta}n(+)$, and
\[
  \dot m\;=\;\lambda\bigl[e^{\Delta\widehat E/2\theta}(1-m)-e^{-\Delta\widehat E/2\theta}(1+m)\bigr]
  \;=\;2\lambda\cosh\frac{\Delta\widehat E}{2\theta}\,\Bigl(\tanh\frac{\Delta\widehat E}{2\theta}-m\Bigr).
\]
Since $\Delta\widehat E=2\theta(\beta m+\alpha)$, this is \eqref{eq:field2}.

\emph{Rest points and stability.} As $\cosh>0$, $\dot m=0$ exactly when
$\phi(m)=0$, that is, when $m$ solves \eqref{eq:tanh}. At a zero $m_*$ the
linearisation of \eqref{eq:field2} is $2\lambda\cosh(\beta m_*+\alpha)\,\phi'(m_*)$,
since $\phi(m_*)=0$, so it has the sign of $\phi'(m_*)$. Since
$\tanh(\beta m_*+\alpha)=m_*$ and $\operatorname{sech}^2=1-\tanh^2$,
$\phi'(m_*)=\beta\operatorname{sech}^2(\beta m_*+\alpha)-1=\beta(1-m_*^2)-1$.
\end{proof}

For $\iota>0$ the parameter $\alpha$ of~\eqref{eq:tanh} reads
\[
  \alpha\;=\;\frac{\iota r}{\theta}\,\bigl(f-f_b\bigr) ,\qquad f_b\;:=\;v_0+\frac{(c-\kappa)\,\bar s}{\iota\kappa} .
\]
At $f=f_b$ the balanced market $m=0$ is an equilibrium,
and we call $f_b$ the \emph{balanced fundamental}. Without supply it is the midpoint $v_0$ of the two views.

\begin{theorem}[Bull and bear equilibria]
\label{thm:pitchfork}
In the two camps of Lemma~\ref{lem:tiltreduction}, with $\beta$ and
$\alpha$ of \eqref{eq:tanh} and with stability for the reduced
migration equation, the following hold.
\begin{enumerate}[label=\textup{(\roman*)}, leftmargin=*]
\item For $\beta\le1$ there is exactly one equilibrium $m_*$. It is asymptotically stable and has
  the sign of $\alpha$, so it is the balanced market $m=0$ when $\alpha=0$. It is
  linearly stable,
  \begin{equation}
    \phi'(m_*)=\beta(1-m_*^2)-1<0 ,
    \label{eq:stableone}
  \end{equation}
  except at $\beta=1$ and $\alpha=0$, where its linearisation
  vanishes.

\item For $\beta>1$ let
  \begin{equation}
    \alpha_{\mathrm{fold}}:=\sqrt{\beta(\beta-1)}-\operatorname{artanh}\sqrt{1-1/\beta}\;>\;0 .
    \label{eq:fold}
  \end{equation}
  \begin{enumerate}[label=\textup{(\alph*)}, leftmargin=*]
  \item When $|\alpha|<\alpha_{\mathrm{fold}}$ there are three equilibria, a
    stable bull $m>0$, a stable bear $m<0$ and an unstable one between them,
    which is $m=0$ when $\alpha=0$.
  \item When $|\alpha|=\alpha_{\mathrm{fold}}$ there are two, a stable one
    with the sign of $\alpha$, and one at the fold that attracts the tilt from
    one side and repels it on the other.
  \item When $|\alpha|>\alpha_{\mathrm{fold}}$ there is only one, and it is
    stable and has the sign of $\alpha$.
  \end{enumerate}
\end{enumerate}
\end{theorem}

\begin{proof}
\emph{Equilibria and stability from a graph.} Let
$g(m):=\operatorname{artanh}m-\beta m$ on $(-1,1)$. Since $\tanh$ is increasing
and $m=\tanh(\operatorname{artanh}m)$, $\phi(m)$ has the sign of $\alpha-g(m)$. By
\eqref{eq:field2} the equilibria are therefore the solutions of $g(m)=\alpha$, and
$m$ increases where $g<\alpha$ and decreases where $g>\alpha$. So an equilibrium is
stable where $g$ increases and unstable where $g$ decreases, and the theorem
follows from the shape of the graph of $g$. Where $g$ increases strictly, the
tilt moves towards the equilibrium from both sides, so the equilibrium is
asymptotically stable even where $g'=0$, as at $\beta=1$ and $\alpha=0$.

\emph{The graph of $g$.} The function $g$ is odd, $g(m)\to\pm\infty$ as
$m\to\pm1$, and $g'(m)=1/(1-m^2)-\beta$. For $\beta\le1$, $g'\ge0$, with equality
at most at $m=0$, so $g$ increases strictly from $-\infty$ to $+\infty$. For
$\beta>1$, $g$ decreases on $|m|<\sqrt{1-1/\beta}$ and increases on
$\sqrt{1-1/\beta}<|m|<1$. Its local maximum and minimum, at
$m=\mp\sqrt{1-1/\beta}$, are $\pm\alpha_{\mathrm{fold}}$ of \eqref{eq:fold}, since
$\beta\sqrt{1-1/\beta}=\sqrt{\beta(\beta-1)}$, and $\alpha_{\mathrm{fold}}>0$
because $g$ decreases from $g(0)=0$ on $[0,\sqrt{1-1/\beta}]$.

\emph{Counting the equilibria.} For $\beta\le1$ the level $\alpha$ meets the
graph of $g$ once, where $g$ increases, so at a stable point, with the sign of
$\alpha$ since $g(0)=0$. For $\beta>1$ and $|\alpha|<\alpha_{\mathrm{fold}}$ it meets
each of the three branches once, at a stable bull $m>\sqrt{1-1/\beta}$, a stable
bear $m<-\sqrt{1-1/\beta}$ and an unstable point between them, which is $m=0$
when $\alpha=0$. For $|\alpha|=\alpha_{\mathrm{fold}}$ it meets the increasing
branch on the side of the sign of $\alpha$ at a stable point, and it touches the
graph at the extremum of $g$ on the other side, where $g-\alpha$ keeps its sign
across the point, so the tilt moves the same way on both sides of it, towards
the point on one side and away from it on the other. For $|\alpha|>\alpha_{\mathrm{fold}}$ it meets only the increasing
branch on the side of the sign of $\alpha$, at a stable point.
\end{proof}

By Theorem~\ref{thm:pitchfork} bull and bear coexist when $\beta>1$ and
$|\alpha|<\alpha_{\mathrm{fold}}$. The condition $\beta>1$ reads
$h+c>\kappa+\theta/r^2$, so a strong enough chartist pull can split the market
even without a herd. For $\iota>0$ the condition $|\alpha|<\alpha_{\mathrm{fold}}$ reads
$|f-f_b|<\theta\,\alpha_{\mathrm{fold}}(\beta)/(\iota r)$, a window of fundamentals around the balanced fundamental,
which widens with $\beta$ and narrows with $\iota$. As $\theta\to0$ with the weights fixed, the two conditions
become
\[
  \iota\,|f-f_b|\;<\;r\,(h+c-\kappa) ,\qquad h+c-\kappa\;>\;0 ,
\]
since then $\alpha_{\mathrm{fold}}(\beta)/\beta$ tends to one. The first says that the fundamental pull is too
weak to break the self-reinforcing herd and chartist pulls, and the second that these pulls outweigh the
responsiveness.

In the plane of $(\alpha,\beta)$ the two fold
curves $\alpha=\pm\alpha_{\mathrm{fold}}(\beta)$ meet at $(0,1)$ in a cusp. Near
$\beta=1$ and $\alpha=0$ the tilt
equation~\eqref{eq:tanh} reduces, at leading order, to
$m^3-3(\beta-1)m-3\alpha=0$, the cusp catastrophe of \citep{Zeeman1974}.
There the cusp describes bull and bear markets among fundamentalists and
chartists, and the jump at a fold is read as a recession, or a crash when the
jump is large. Here the cusp
follows from the free energy, with
$\beta$ in the role of the proportion of chartists and $\alpha$
in that of the fundamentalists' excess demand.

\begin{remark}[Analogues of the tilt equation]
\label{rem:tiltanalogues}
Equations~\eqref{eq:tanh} and \eqref{eq:field2} are the two-camp herding
equations of \citep{Lux1995}, with its bias $a_0$ in the role of $\alpha$. There, with instantaneous clearing, the stable
equilibria are the balanced market for $\beta<1$
and a bull and a bear for $\beta>1$, priced by a clearing price linear in $m$, which is the case $\alpha=0$ of Theorem~\ref{thm:pitchfork}.
The bifurcation at $\beta=1$ is the analogue of that of the discrete
choice with social interactions of \citep{BrockDurlauf2001} and of those that the adaptive belief system of \citep{BrockHommes1998}
shows as the intensity of choice grows, with trend chasers, a pitchfork followed by cycles and
chaos.
The tilt equation is also the Curie--Weiss
equation, with $\beta$ as the coupling and $\alpha$ as the external field, both set here by the market. Its
solutions are the critical points of the associated free energy, a primitive of
$\operatorname{artanh}m-\beta m-\alpha$, which decreases along~\eqref{eq:field2} and has the stable equilibria as its
minima. For $\alpha=0$ this free energy is, up to a constant, that of
\citep{ErbarFathiLaschosSchlichting2016}, which loses convexity at $\beta=1$.
\end{remark}

\section*{Acknowledgements}
The author is grateful to R.\,S.~MacKay for discussions and for pointing
out the relevant work of Zeeman.

\end{document}